\documentclass[autodetect-engine, 12pt]{article}
\usepackage{design_ASC}
\usepackage{bm}

\title{Criteria of Cuspidal Mond Singularities and Their Adjacency} 

\author{Atsuki Hiramatsu \\ 
    \footnotesize
    Department of Mathematics, Saitama University\\
    \footnotesize
    255 Shimo-Okubo, Sakura-ku, Saitama 338-8570, Japan\\
    \footnotesize
    E-mail addresses: \texttt{a.hiramatsu.454@ms.saitama-u.ac.jp}
}

\date{\today} 

\begin{document}
\setlength{\droptitle}{-5em}    
\maketitle

\begin{abstract}
    In this paper, we study frontal map-germs from the plane to space within the framework of the Fukui frame and establish recognition criteria for cuspidal Mond singularities in terms of geometric invariants. Using coordinate transformations adapted to the Fukui frame, we reduce such map-germs to a frontal normal form governed by the $\mathcal{K}^T$-equivalence class of an associated function-germ. This unified setting yields explicit criteria for cuspidal edges, cuspidal cross caps, and cuspidal $S_k^\pm$, $B_k^\pm$, $C_k^\pm$, and $F_4$ singularities. We also analyze simplicity under deformations preserving the frontal condition, showing that frontal simplicity corresponds to the $\mathcal{K}^T$-simplicity of the associated function-germ, and describe adjacency relations among cuspidal Mond singularities via the Fukui invariants. Finally, we apply our criteria to tangent developables and verify their agreement with known results, while characterizing non-simplicity within the class of frontal map-germs in terms of the vanishing of the torsion and its first four derivatives.   
\end{abstract}


\section{Introduction}
        From a geometer's point of view, singularities are traditionally objects to be avoided if possible. In recent years, however, the study of singular surfaces in a differential geometric context has developed significantly and attracted considerable attention. The first step in investigating singular surfaces is to determine their singularity types, making it crucial to establish effective recognition criteria. Although criteria for singularity types have been developed by Saji, Umehara, Yamada, Izumiya, and others, these conditions generally involve higher-order derivatives and become increasingly complicated as the singularities degenerate. Consequently, it is natural and appealing to introduce suitable differential geometric invariants to characterize them. This motivates us to regard a singular surface as a smooth map, construct its normal form in a differential geometric sense, and define appropriate invariants to distinguish its singularity types. The purpose of this paper is to carry out this program for cuspidal Mond singularities and to present recognition criteria for their singularity types.

    Throughout this paper, two map-germs are said to be \(\mathcal{A}\)-equivalent if they agree up to source and target diffeomorphism germs. Cuspidal edges and cuspidal cross caps are typical examples of non-isolated singularities, whose differentials have rank one along a smooth curve in the source. Such singularity types can be recognized in terms of geometric invariants. For example, the cuspidal curvature characterizes a cuspidal edge \cite{MSUY}, and Saji gave coordinate-free geometric criteria for cuspidal \(S_k^\pm\)-singularities for \(k\ge 1\) \cite{SSk}. The case \(k=0\), often called a cuspidal cross cap, is excluded from that criterion; in the normal form of a cuspidal edge introduced by Fukui \cite{FukuiSW}, it is characterized by the vanishing of the cuspidal curvature together with the non-vanishing of its derivative along the singular curve.
    
    Fukui introduced a normal form for cuspidal edges using an orthonormal frame adapted to the singular curve \cite{FukuiSW}. In this transverse expansion, the coefficient functions are geometric invariants of cuspidal edges, and we refer to the associated frame and coordinates as the Fukui frame. In Section~\ref{sec:ReductionFukui}, we show that a map-germ parameterized by the Fukui frame can be reduced, up to \(\mathcal{A}\)-equivalence, to a frontal normal form governed by a function-germ determined by the Fukui invariants, whose \(2\)-jet is \(\mathcal{A}\)-equivalent to the fold-type \(2\)-jet $(x,y^2,0)$.
    
        In \cite{Mclass}, Mond classified map-germs from the plane to space up to \(\mathcal{A}\)-equivalence (Table \ref{tab:IntroMondSing}). In particular, map-germs with fold-type \(2\)-jet admit a normal-form representation whose \(\mathcal{A}\)-equivalence is governed by the \(\mathcal{K}^T\)-equivalence of the associated function-germ (Proposition~\ref{prop:AKeq}). Recall that a map-germ is \(\mathcal{A}\)-simple if only finitely many \(\mathcal{A}\)-equivalence classes occur in sufficiently small deformations; the relevant classes in Mond's classification are listed in {Table \ref{tab:KTorbits}}.
        \begin{table}[h!]
            \centering
            \begin{tabular}{cccc}\hline
                Name & Germs &  $\mathcal{A}$-codim. & Thier frontalisation \\\hline
                $S_0$ & $(x,y^2,yx)$ & $k$ & $(x,y^2,y^3x)$\\
                $S_k^\pm$ ($k\geq 1$) & $(x,y^2,y(y^2\pm x^{k+1}))$ & $k$ & $(x,y^2,y^3(y^2\pm x^{k+1}))$ \\
                $B_k^\pm $ ($k\geq 2$) & $(x,y^2,y(y^{2k}\pm x^2))$ & $k$ & $(x,y^2,y^3(y^{2k}\pm x^2))$\\
                $C_k^\pm $ ($k\geq 3$) & $(x,y^2,y(xy^{2}\pm x^k))$ & $k$ & $(x,y^2,y^3(xy^{2}\pm x^k))$\\
                $F_4$ & $(x,y^2,y(x^3+y^4))$ & $6$ & $(x,y^2,y^3(x^3+y^4))$\\
                $H_k$ ($k\geq2$) & $(x,xy+y^{3k-1},y^3)$ & $k+2$ & -
            \end{tabular}
            \caption{Simple $\mathcal{A}$-orbits of fold type map germs and their frontalisation.}
            \label{tab:IntroMondSing}
        \end{table}

    In \cite{CBO}, Mu\~{n}oz-Cabello, Nu\~{n}o-Ballesteros, and Oset. Sinha introduced frontalisation (Definition~\ref{def:frontalisation}), passing from Mond's normal-form germs to frontal map-germs (Right of Table \ref{tab:IntroMondSing}). Studying frontal map-germs within the Fukui frame allows us to treat these singularities in a common normal-form setting. In particular, we obtain recognition criteria for cuspidal edge, cross cap, \(S_k^\pm\), \(B_k^\pm\), \(C_k^\pm\), and \(F_4\) singularities in terms of the Fukui invariants {(Section \ref{sec:Criteria})}.
    
    We further investigate simplicity within the class of frontal map-germs. Because the singularities considered here are non-isolated, we restrict deformations to those preserving the frontal condition, and call a germ simple as a frontal if only finitely many frontal \(\mathcal{A}\)-equivalence classes appear in sufficiently small deformations preserving frontal. Reducing deformations preserving frontal to the same normal-form setting leads to the \(\mathcal{K}^T\)-simplicity of the corresponding function-germ. Finally, we examine adjacency relations among cuspidal Mond singularities in terms of boundary relations of \(\mathcal{A}\)-orbits under deformations preserving frontal, describing their degenerations via the Fukui invariants.
        $$\xymatrix@C=50pt{
            cS_0 & cS_1 \ar@{-}[l] & cS_2 \ar@{-}[l] & cS_3 \ar@{-}[l] & cS_4 \ar@{-}[l] & \cdots \ar@{-}[l] \\
            && cB_2 \ar@{-}[ul] & cB_3 \ar@{-}[l] \ar@{-}[ul] & cB_4 \ar@{-}[l] \ar@{-}[ul] & \cdots \ar@{-}[l] \ar@{-}[ul] \\
            &&& cC_3 \ar@{-}[ul] \ar@{-}[uul] & cC_4 \ar@{-}[l] \ar@{-}[ul] \ar@{-}[uul] & \cdots \ar@{-}[l] \ar@{-}[ul] \ar@{-}[uul] \\
            &&&& cF_4 \ar@{-}[lu] 
        }$$
    
    This paper is organized as follows. In Section \ref{sec:preliminary}, we recall the Fukui frame, review Mond's classification and \(\mathcal{K}^T\)-equivalence, and introduce frontalisation. In Section \ref{sec:wholeCriteria}, we establish the normal form for map-germs parameterized by the Fukui frame and derive criteria for cuspidal Mond singularities in terms of the Fukui invariants. In Section \ref{sec:adjacency}, we study adjacency relations among cuspidal Mond singularities and analyze their simplicity as frontal maps. Finally, Section \ref{sec:application}, we apply the criteria obtained here to tangent developables and verify that they agree with known results.

\section{Preliminary} \label{sec:preliminary}

\subsection{The definition of Fukui frame} \label{sec:Fukui}
    In this section, we recall Fukui frame of a cuspidal edge following Fukui \cite{FukuiSW}. Surfaces with Fukui frame may have a cuspidal cross cap at the origin.

    Let $\gamma : \R, \bm{0} \rightarrow \R^3,\bm{0}$ be a regular curve with arc length parameter $s$, and Let $\{ \bm{t}, \bm{n}, \bm{b} \}$ denote its Frenet-Serret frame. We consider a map-germ $f:\R^2, \bm{0} \rightarrow \R^3, \bm{0}$ representing a singular surface satisfies the following conditions:
    
    There is a sequence $\{\bm{f}_k:\R,\bm{0} \rightarrow \R^3,\bm{0}, s\mapsto \bm{f}_k(s) \}_{k=1,2,\dots}$ of $C^\infty$-maps such that
        \begin{itemize}
            \item[\ronumi] for sufficiently large $m \in \N$, the following holds:
                \begin{equation}\label{eq:AsymptoticExpantion}
                    f(s,t) = \gamma(s) + \sum_{k=1}^{m} \bm{f}_k(s) \frac{t^k}{k!} + O^{m+1}(t),
                \end{equation}
            \item[\ronumii] the singular set of $f$ is given by $S(f) = \qty{t=0}$, 
            \item[\ronumiii] for $k=1,2,\dots$, the vector $\bm{f}_k(s)$ are orthogonal to $\gamma'(s)$, where $'$ denotes the derivative with respect to the arc length parameter $s$, and 
            \item[\ronumiv] The quantity $t^2/2$ is an arc length parameter of the restriction of $f$ along $t$ in the $\bm{n}$, $\bm{b}$ plane, that is, 
                $$\langles{f_t(s,t), f_t(s,t)} = t^2.$$
        \end{itemize}
    We have $f_t(s,0) = \bm{f}_1(s)$ substituting \eqref{eq:AsymptoticExpantion} to $t=0$, and $\langles{f_t(s,0), f_t(s,0)} = 0$ by condition \ronumiii{}. Then, We conclude that $\bm{f}_1 = 0$. We remark that the vector field $\eta = \partial_t$ is a null vector filed on $S(f)$, i.e., $df(\eta) = 0$ on $S(f)$. 

    When the curvature $\kappa$ of the singular locus $\gamma$ is nonzero, we have the following Frenet-Serret formula for $\gamma$:
        $$\vecTri{\bm{t}'}{\bm{n}'}{\bm{b}'} = \qty(\begin{array}{ccc}
             0 & \kappa & 0  \\
             -\kappa & 0 & \tau \\
             0 & \tau & 0
        \end{array}) \vecTri{\bm{t}}{\bm{n}}{\bm{b}}$$
    Let us define $\theta(s)\in [0,\pi]$ by $\cos \theta = | \bm{t} \ \bm{b} \ \bm{f}_2|$. This angle $\theta(s)$ represents a deviation of the vector $\bm{f}_2(s)$ from the plane spanned by $\{ \bm{n}(s), \bm{b}(s) \}$. When we denote $\bm{a}_1 = \bm{t}$, $\bm{a}_2 = \cos\theta \bm{n} - \sin \theta \bm{b}$ and $\bm{a}_3 = \bm{a}_1\times\bm{a}_2 = \sin \theta \bm{n} + \cos \theta \bm{b}$, the surface $f(s,t)$ is rewritten as follows in a new orthogonal frame $\{ \bm{a}_1, \bm{a}_2, \bm{a}_3 \}$:
        \begin{equation} \label{eq:FukuiNormalForm}
            \begin{split}
                f(s,t) &= \gamma(s) + \sum_{k=2}^m \qty{a_k(s) \frac{t^k}{k!}} \bm{a}_2(s) + \qty{\sum_{k=2}^m b_k(s) \frac{t^k}{k!}}\bm{a}_3(s) + O^{m+1}(t)\\
                &= \gamma(s) + a(s,t)\bm{a}_2(s) + b(s,t)\bm{a}_3(s) + O^{m+1}(t),
            \end{split}
        \end{equation}
    where $a_k(s) = \langles{\bm{f}_k(s), \bm{a}_2(s)}$ and $b_k(s) = \langles{\bm{f}_k(s), \bm{a}_3(s)}$. We call this frame $\{ \bm{a}_1, \bm{a}_2, \bm{a}_3 \}$ \textbf{Fukui frame}.

    \begin{lem}\label{lem:FukuiFormCoeff}[\cite{FukuiSW}, Lemma 1.4.]
        The coefficients $a_k(s)$ ($k \geq 3$) are determined inductively by lower order terms of $b(s,t)$. More precisely, $a_k(s)$ is determined by $b_2(s)$, $b_3(s)$, $\dots$, $b_{k-1}(s)$. In particular, $a_2(s)=1$, $b_2(s)=0$, $a_3(s)=0$, $a_4(s)=-\frac{3}{4}b_3(s)^2$, $a_5(s)=-2b_3(s)b_4(s)$.
    \end{lem}

    \begin{proof}
        From the condition \ronumi{}, we have
            $$t^2 = \langles{f_t, f_t} = \langles{\bm{f}_2, \bm{f}_2} t^2 + \langles{\bm{f}_2, \bm{f}_3} t^3 + \sum_{k=4}^m \qty{2\frac{\langles{\bm{f}_2, \bm{f}_k}}{(k-1)!} + \sum_{k=2}^{k-2} \frac{\langles{\bm{f}_{i+1}, \bm{f}_{k-i+1}}}{i!(k-i)!}}t^k.$$
        Since $\bm{a}_2=\bm{f}_2$ and $\bm{f}_k$ is written by $a_k \bm{a}_2 + b_k \bm{a}_3$, in particular $\bm{f}_2 = a_2 \bm{a}_2 + b_2 \bm{a}_3$ and $\bm{f}_3 = a_3 \bm{a}_2 + b_3 \bm{a}_3$, we obtain $a_2=1$, $b_2=0$, $a_3 = \langles{\bm{f}_3, \bm{a}_2} = \langles{\bm{f}_3, \bm{f}_2} = 0$ and $a_k = \langles{\bm{f}_k, \bm{f}_2}$. Therefore $a_k$ ($k\geq 3$) are determined inductively by $b_3, b_4, \dots b_{k-1}$, inductively.
    \end{proof}

    The functions $b_k(s)$ are known as invariants of cuspidal edges under orientation-preserving diffeomorphisms of the source preserving the singular curve and its orientation, together with rotation of $\R^3$ (see \cite[Remark 1.5.]{FukuiSW}). In addition, $b_k$ appears in the criteria for a cuspidal edge, a cuspidal cross cap, and so on.

    \begin{fact}[\cite{FukuiSW}, Proposition 1.6.] \label{fact:INV}
        Let $f:\R^2,\bm{0} \rightarrow \R^3,\bm{0}$ be a map parameterized by Fukui frame. We have that \vspace{-0.5em}
        \begin{itemize}
            \item the singularity of $f$ is cuspidal edge if $b_3(0) \not = 0$, and \vspace{-0.5em}
            \item the singularity of $f$ is cuspidal cross cap if $b_3(0) = 0$, $b_3'(0) \not= 0$.
        \end{itemize}
    \end{fact}
    
    \begin{proof}
        See Appendix B in \cite{FukuiSW}.
    \end{proof}

    \begin{fact}[\cite{HPS}, Proposition 2.3.] \label{fact:cS1}
        Let $f:\R^2,\bm{0} \rightarrow \R^3,\bm{0}$ be a map parameterized by Fukui frame. The singularity of $f$ is the cuspidal $S_1$-singularity at $\bm{0}$ if $b_3(0) = b_3'(0) = 0$, $b_5(0)b_3^{(2)}(0) \not= 0$.
    \end{fact}

    This proposition implies that $f:\R^2,\bm{0} \rightarrow \R^3,\bm{0}$ has a cuspidal $S_k$ if and only if $b_3(0)=\cdots=b_3^{(k)}(0)=0$ and $b_5(0)b_3^{(k+1)}\not=0$. We will prove this by changing coordinates for a map-germ parameterize by Fukui frame.


\subsection{Fold-type singularities and $\mathcal{K}^T$-equivalent}\label{sec:Keq}
    According to Mond \cite{Mclass}, map-germs $f:\R^2,0\to\R^3,0$ are classified by their 2-jet $j^2f$. When 2-jet $j^2f$ is $\mathcal{A}$-equivalent to $(x,y^2,0)$, Mond showed that $f$ is $\mathcal{A}$-equivalent to $(x,y^2,yp(x,y^2))$, where $p$ is a function germ $\R^2,0\to\R,0$. We call $(x,y^2,yp(x,y^2))$ a \textbf{fold type map germ}. The germs $(x,y^2,yp(x,y^2))$ are classified according to $p(x,y^2)$.

    \begin{prop}[\cite{Mclass}, Theorem 4.1:1]\label{prop:2jet}
        Map germs $\R^2,0\to\R^3,0$ whose 2-jet is $\mathcal{A}$-equivalent to $(x,y^2,0)$ are $\mathcal{A}$-equivalent to $(x,y)\mapsto(x,y^2,yp(x,y^2))$, where $p$ is a function germ $\R^2,0\to\R,0$.
    \end{prop}
    \begin{proof}
        Let a diffeomorphism $\Psi:\R^3,0\to\R^3,0$ be given by $\Psi(X,Y,Z)=(X,Y,Z-\psi(X,Y))$. Then there exists a function germ $\psi:\R^2,0\to\R,0$ such that $(x,y^2,yp(x,y^2))=\Psi\circ f(x,y)$.
    \end{proof}

    Let $T:\R^2\to\R^2$ be $(x,y)\mapsto (x,-y)$ and $h:\R^2\to\R^2$ be $(x,y)\mapsto (x,y^2)$. The function germ $p:\R^2,0\to\R,0$ is in $\mathcal{O}_2:=\qty{p:\R^2,0\to\R,0}$, but the 3rd component of the Mond type map $(x,y^2,yp(x,y^2))$ is the pull-back of $p$ for $h$. Thus, $\bm{\mathcal{O}_2^T}:=\qty{p:\R^2,0\to\R\ |\ p\circ T=p}$ is to classify the fold type map germs, so diffeomorphisms in $\Diff(\R^2):=\qty{\varphi:\R^2,0\to\R^2,0}$ acting on $\mathcal{O}_2^T$ commute with $T$. We denote $\qty{\varphi\in\Diff(\R^2)\ |\ \varphi\circ T = T\circ\varphi}$ by \textbf{$\Diff^T(\R^2)$}.
        $$\xymatrix{
            \mathcal{O}_2 \ar[d]_{T^*} \ar[r]^{\varphi^*} & \mathcal{O}_2 \ar[d]^{T^*} \\
            \mathcal{O}_2 \ar[r]_{\varphi^*} & \mathcal{O}_2  \ar@{}[lu]|{\circlearrowright}
        }\ \ \ \ \ \  \raisebox{-2em}{$\leadsto$}\ \ \ \ \ \ \xymatrix{
            \Diff(\R^2) \ar@{}[r]|*-{\times} \ar@{}[d]|*-{\cup} & \mathcal{O}_2 \ar[r] \ar@{}[d]|*-{\cup} & \mathcal{O}_2 \ar@{}[d]|*-{\cup} \\
            \Diff^T(\R^2) \ar@{}[r]|*-{\times} & \mathcal{O}_2^T \ar[r] \ar@(dr,dl)[]^{T^*} & \mathcal{O}_2^T \ar@(dr,dl)[]^{T^*}
        }$$
    The subring $\mathcal{O}_2^T$ of the ring of function germs $\mathcal{O}_2$ is a local ring, and the maximal ideal of $\mathcal{O}_2^T$ is denoted by $\bm{\mathfrak{m}}_2^T=\mathfrak{m}_2\cap\mathcal{O}_2^T$, where $\mathfrak{m}_2$ is the maximal ideal of $\mathcal{O}_2$.
    
    \begin{dfn}[\cite{Mclass}]
        The function germs $h^*p$, $h^*q\in\mathcal{O}_2^T$ are \textbf{$\mathcal{K}^T$-equivalent} if there exists a unit $u\in\mathcal{O}_2^T\backslash\mathfrak{m}_2^T$ and a diffeomorphism $\varphi\in\Diff^T(\R^2)$ such that $h^*p=(h^*u)\cdot (h^*q\circ \varphi)$.
    \end{dfn}
        
    \begin{lem}[\cite{Mclass}, In proof of Proposition 4.1:6]
        The first component of any $\varphi\in\Diff^T(\R^2)$ must be even in $y$, and the second component must be odd in $y$.
    \end{lem}
    \begin{proof}
        We have $\varphi\circ T=T\circ\varphi$ because of $\varphi\in\Diff^T(\R^2)$. Composing with $h$ and replacing $(x,-y)$ by $(x,y)$,
            $$h\circ\varphi(x,y) = h\circ\varphi\circ T(x,-y) = h\circ T\circ\varphi(x,-y) = h \circ\varphi(x,-y).$$
        We set $\varphi(x,y)=(a(x,y),b(x,y))$, then
            $$(a(x,-y),b(x,-y)^2) = h\circ\varphi(x,-y) = h\circ \varphi(x,y) = (a(x,y),b(x,y)^2)$$
        Thus, the first component $a$ of $\varphi$ is even in $y$, and the second component $b$ of $\varphi$ satisfies $b(x,y) =\pm b(x,-y)$. Since $\varphi$ is a diffeomorphism, the Jacobian $\det J_{\varphi}(0)$ is nonzero. That is
            $$0\not=\det\qty(\begin{matrix}
                a_x(0,0) & a_y(0,0) \\
                b_x(0,0) & b_y(0,0)
            \end{matrix}) = \det\qty(\begin{matrix}
                a_x(0,0) & 0 \\
                b_x(0,0) & b_y(0,0)
            \end{matrix}) = a_x(0,0)b_y(0,0)$$
        Thus, the second component $b$ must be odd in $y$ whenever $\varphi$ is a diffeomorphism.
    \end{proof}

    \begin{prop}[\cite{Mclass}, Theorem 4.1:1] \label{prop:AKeq}
        Two germs 
            $$f_1(x,y):=(x,y^2,yp_1(x,y^2))\ \ \ \text{and}\ \ \ f_2(x,y):=(x,y^2,yp_2(x,y^2)),$$
        where $p_1,p_2\not\in(\mathfrak{m}_2^T)^\infty$ are $\mathcal{A}$-equivalent if and only if the function germs $p_1(x,y^2)$ and $p_2(x,y^2)$ are $\mathcal{K}^T$-equivalent.
    \end{prop}
    \begin{proof}
        The function germ $p_1(x,y^2)$ is $\mathcal{K}^T$-equivalent to the function germ $p_2(x,y^2)$. That is, there exists an unit $u=t(x,y^2)\in\mathcal{O}_2^T\backslash\mathfrak{m}_2^T$ and a diffeomorphism $\varphi(x,y)=(r(x,y^2),ys(x,y^2))\in\Diff(\R^2)^T$ such that
            $$t(x,y^2)p_1(r(x,y^2),y^2s(x,y^2)^2) = p_2(x,y^2).$$
        The following maps are diffeomorphisms of $\R^3,0$ onto $\R^3,0$ by the inverse map theorem, $t(0,0)\not=0$, and $s(0,0)\not=0$.
            $$\Psi:(X,Y,X)\mapsto(X,Y,t(X,Y)Z)$$
            $$\Psi_1:(X,Y,Z)\mapsto(r(X,Y),Ys(X,Y)^2,Z)$$
            $$\Psi_2:(X,Y,Z)\mapsto(X,Y,Z/s(X,Y)^3)$$
        Therefore, the map germ $f_1$ is $\mathcal{A}$ equivalent to $f_2$ by the following calculations.
            $$\begin{array}{rcl}
                \Psi_2\circ\Psi\circ f_1\circ\varphi &=& \Psi_2\circ\Psi\circ\vecTri{r(x,y^2)}{y^2s(x,y^2)^2}{ys(x,y^2)^3p_1(r(x,y^2),y^2s(x,y^2)^2)} \\
                &=& \vecTri{r(x,y^2)}{y^2s(x,y^2)^2}{t(x,y^2)yp_1(r(x,y^2),y^2s(x,y^2)^2)}\ =\  \vecTri{r(x,y^2)}{y^2s(x,y^2)^2}{yp_2(x,y^2)}\\
            \end{array}$$
            $$\Psi_1\circ f_2 = \Psi_1\circ(x,y^2,yp_2(x,y^2)) = (r(x,y^2), y^2s(x,y^2)^2, yp_2(x,y^2))$$
        The converse follows in the same way by construction diffeomorphisms.
    \end{proof}
    \begin{rmk}
        There is a typographical error in the formula for the diffeomorphism $\Psi_1^{-1}$ in the proof of Proposition 4.1:6 in \cite{Mclass}.
    \end{rmk}

    A map-germs $f:\R^2,0\to\R^3,0$ is said to be {$\mathcal{A}$-simple} if there is finite number of $\mathcal{A}$-equivalence classes such that for any smooth deformation $F:\R^2\times\R^d,0\to\R^3,0$ of $f$ (i.e., $F(x,0)=f(x)$) and every $(x,t)\in\R^3\times\R^d$ in a sufficient small neighborhood of $0\in \R^3\times\R^d$, the germ of $f_t(x):=F(x,t)$ at $x\in\R^2$ lies in one of these $\mathcal{A}$-equivalence classes. For instance, the $\mathcal{A}$-equivalence class of Whitney umbrella $(x,y)\mapsto(x,y^2,xy)$ consists of immersion germ and itself germ at the origin since Whitney umbrella has stable map-germ $\R^2\to\R^3$. More precisely, when deformations do not fix the origin, a perturbation such as $(x,y^2,xy+ax)$ yields $\mathcal{A}$-orbits of immersions. 

    Similarly, a function-germ $p\in \mathcal{O}_2^T$ is said to be \textbf{$\mathcal{K}^T$-simple} if there are finite number of $\mathcal{K}^T$-equivalence classes such that, for any smooth deformation $P:\R^2\times\R^d,0\to\R^2,0$ of $p$ (i.e., $P(x,0)=p(x)$) and every $(x,t)\in\R^2\times\R^d$ in a sufficient small neighborhood of $0\in \R^2\times\R^d$, the germ of $p_t(x):=P(x,t)$ at $x\in\R^2$ lies in one of these $\mathcal{K}^T$-equivalence classes. 

    Table \ref{tab:KTorbits} lists the simple $\mathcal{K}^T$-classes of germs in $\mathfrak{m}_2^T$ classified by Mond \cite{Mclass}. Regarding these germs as elements of $\mathcal{O}_2$, Table \ref{tab:KTorbits} forms part of Arnold's list \cite{Arnold} compatible with $T(x,y)=(x,-y)$. Simple fold-type map-germs in Table \ref{tab:MondSing} were obtained from classification in Table \ref{tab:KTorbits}. We call a normal form of the list or a function-germ $\mathcal{K}^T$-equivalent to such a normal form a $\mathcal{K}^T$-singularity. According Remark 4.1:18 (1) in \cite{Mclass}, the names given here (except for $S_k$ and $T_k$) are those under which these germs, viewed as elements of $\mathcal{O}_2$, appear in Arnold's list \cite{Arnold}.

    \begin{table}[h!]
        \centering
        \begin{tabular}{cccc}\hline
            Name & Normal form & $\mathcal{K}^T$-codim. & Determinacy \\\hline
            Regular & $x$ & 0 & - \\ 
            $S_k$ ($k\geq 1$) & $y^2+x^{k+1}$ & $k$ & $k+1$ \\
            $T_k$ ($B_k$) ($k\geq 2$) & $y^{2k}+x^2$ & $k$ & $2k$ \\
            $D_k$ ($C_k$) ($k\geq 3$) & $xy^{2}+x^k$ & $k$ & $k$ \\
            $E_6$ ($F_4$) & $x^3+y^4$ & $4$ & $4$ \\
        \end{tabular}
        \caption{Simple $\mathcal{K}^T$-orbits.}
        \label{tab:KTorbits}
    \end{table}
    
    \begin{prop}[\cite{Mclass}, Theorem 7:3] \label{prop:Adeform}
        Let $p(x,y^2)$ be in $\mathfrak{m}^T_2$ and $f_t$ be any one parameter family of $(x,y^2,yp(x,y^2))$ with singularity at the origin. Then, there exist an one parameter family $p_t\in\mathfrak{m}_2^T$ of the function germ $p$ such that $f_t\sim_\mathcal{A}(x,y^2,yp_t(x,y^2))$.
    \end{prop}
    \begin{proof}
        We assume that the function germ $p(x,y^2)$ is $\mathcal{K}^T$-equivalent to $x$, i.e. $p$ is non-singular. Then, $f$ is $\mathcal{A}$-stable since $f$ is $\mathcal{A}$-equivalent to $(x,y^2,xy)$ by Proposition. \ref{prop:AKeq}. Hence, we may assume that $p(x,y^2)$ is singular at the origin, i.e., $j^1p(0,0)=0$. We set one parameter family of $(x,y^2,yp(x,y^2))$ by $f_t$ and projection $(X,Y,Z)\mapsto(X,Y)$ and $(X,Y,Z)\mapsto Z$ by $\pi_1$ and $\pi_2$, respectively. 

        For sufficiently small $t$, the image of $df_t$ at $0$ is one dimension since $f_t$ has a singularity at the origin and 
            $$\dim_\R df_0(T_0\R^2) = \dim_\R\langles{\vecTri{1}{0}{0},\vecTri{0}{0}{0}}=1.$$
        The unit vector of $df_t(T_0\R^2)$ is denoted by $\xi_t\in\R^3$. As a kernel direction of $d\pi$ is $(0,0,1)$ and $\xi_0\times(0,0,1)\not=0$, where $\times$ means cross product, cross product between $\xi_t$ and a kernel direction of $d\pi$ is non zero in small $t$. Therefore,
            $$\dim d(\pi\circ f_t)(T_0\R^2) = \dim d\pi(df_t(T_0\R^2)) = \dim d\pi(\langles{\xi_t}_\R) = 1.$$
        We set $\lambda_t(x,y):=\det d(\pi\circ f_t)_{(x,y)}$. The singular curve $\lambda_t^{-1}(0)$ of the plane map $\pi\circ f_t:\R^2,0\to\R^2,0$ is regular in a small $t$ due to the implicit function theorem and $d\lambda_0(0,0)=2dy\not=0$.

        We set a kernel unit vector of $d(\pi_1\circ f_t)_0$ by $\eta_t$. In a small $t$, $\pi\circ f_t$ has fold singularity at the origin, i.e., $\eta_t\lambda_t\not=0$ since $\pi\circ f_0=(x,y^2)$ i.e., $\eta_0\lambda_0\not=0$. Thus, there exist diffeomorphisms $\hat{\varphi}_t,\hat{\psi}_t:\R^2,0\to\R^2,0$ such that $\hat{\psi}_t\circ (\pi\circ f_t)\circ\hat{\varphi}_t = (x,y^2)$ with $\hat{\varphi}_0,\hat{\psi}_0 = id_{\R^2}$. We denote a diffeomorphism $(X,Y,Z)\mapsto(\hat{\psi}_t(X,Y),Z)$ by $\psi_t$. Then, the following holds.
            $$\psi_t\circ f_t\circ\hat{\varphi}_t = (\hat{\psi}_t\circ(\pi\circ f_t),\pi_2\circ f_t)\circ\hat{\varphi}_t = (x,y^2, (\pi_2\circ f_t)\circ \hat{\varphi}_t)$$
        Here, at $t=0$, the third component of $\psi_t\circ f_t\circ\hat{\varphi}_t$ is $(\pi_2\circ f_0)\circ \hat{\varphi}_0=yh^*p$.

        From Proposition \ref{prop:2jet}, the diffeomorphism $\bar{\psi}_t:\R^3,0\to\R^3,0$ exists such that the third component of $\bar{\psi}_t\circ\psi_t\circ f_t\circ\hat{\varphi}_t$ is odd function with respect to $y$. It is denoted by $yH(x,y,t)$. For small $t$, $H(x,y,t)$ is a deformation of $p\in \mathfrak{m}_2^T$ since $(\pi\circ f_0)\circ\hat{\varphi}_0$ is an odd function with respect to $y$ in $\mathcal{O}_2^T$. Moreover, we calculate Jacobi matrix of $(x,y^2,yH(x,y,t))$ at the origin, then
            $$\left.\qty(\begin{matrix}
                1 & 0\\ 0 & 2y \\ y\pardiff{H(x,y,t)}{x} & H(x,y,t)+y\pardiff{H(x,y,t)}{y}
            \end{matrix})\right|_{(x,y)=(0,0)} = \qty(\begin{matrix}
                1 & 0\\ 0 & 0 \\ 0 & H(0,0,t)
            \end{matrix}).$$
        Consequently, $H(0,0,t)=0$ because $f_t$ has a singularity at the origin. Since $H(x,y,t)\in \mathfrak{m}_2^T$, written $p_t(x,y^2):=H(x,y,t)$ shows that then $f_t$ is $\mathcal{A}$-equivalent to $(x,y^2,yp_t)$.
    \end{proof}

    \begin{lem}\label{lem:AKsimple}
        Let $h^*p$ be in $\mathfrak{m}^T_2$ and $f$ be a map germ $(x,y)\mapsto (x,y^2,yp(x,y^2))$. The map germ $f$ is $\mathcal{A}$-simple if and only if the function-germ $h^*p$ is $\mathcal{K}^T$-simple.
    \end{lem}
    \begin{proof}
        We define a mapping from $h^*p\in \mathfrak{m}_2^T$ to fold type map germ $(x,y^2,yp(x,y^2))$. This mapping induced a bijection from $\mathcal{K}^T$-orbit to $\mathcal{A}$-orbit modulo $\mathcal{K}^T$-equivalence and $\mathcal{A}$-equivalence, respectively.
    \end{proof}
    
    By Lemma \ref{lem:AKsimple}, Mond's classification of $\mathcal{A}$-simple map-germs from $R^2,0$ to $\R^3,0$ with 2-jet $(x,y^2,0)$ is summarized in Table \ref{tab:MondSing}.

    \begin{table}[h!]
        \centering
        \begin{tabular}{cccc}\hline
            Name & Germs &  $\mathcal{A}$-codim. \\\hline
            $S_0$ & $(x,y^2,yx)$ & $k$ \\
            $S_k^\pm$ ($k\geq 1$) & $(x,y^2,y(y^2\pm x^{k+1}))$ & $k$ \\
            $B_k^\pm $ ($k\geq 2$) & $(x,y^2,y(y^{2k}\pm x^2))$ & $k$ \\
            $C_k^\pm $ ($k\geq 3$) & $(x,y^2,y(xy^{2}\pm x^k))$ & $k$ \\
            $F_4$ & $(x,y^2,y(x^3+y^4))$ & $6$ \\
            $H_k$ ($k\geq2$) & $(x,xy+y^{3k-1},y^3)$ & $k+2$
        \end{tabular}
        \caption{Simple $\mathcal{A}$-orbits of fold type map germs.}
        \label{tab:MondSing}
    \end{table}

    \begin{rmk}
        We do not treat $H_k$ singularity here, because the 2-jet of $H_k$ singularity is $(x,xy,0)$, whereas the 2-jet of a map germs in parameterized by Fukui frame is $(x,y^2,0)$ from \eqref{eq:2jet}.
    \end{rmk}

        

\subsection{Frontal map and cuspidal Mond singularities}
    The map germ $\R^2,0\to\R^3,0$ is called \textbf{frontal} if there exists a smooth unit normal vector field $\nu:\R^2,0\to S^2$ along $f$. For instance, a Whitney umbrella (or cross cap) $(x,y)\mapsto (x,y^2,xy)$ is not frontal, whereas a cuspidal cross cap $(x,y)\mapsto(x,y^2,xy^3)$ is frontal. Although fold-type map-germs $(x,y^2,yp(x,y^2))$ are generally not frontal, Muñoz-Cabello, Nuño-Ballesteros and Oset introduced a way to frontalise them \cite{CBO}.
    
    \begin{dfn}[\cite{CBO}, Definition 3.5] \label{def:frontalisation}
        Let $p(x,y^2)\in \mathfrak{m}_2^T$ and let $f:\R^2,0\to\R^3,0$ be given by $f(x,y) = (x,y^2,yp(x,y^2))$. We define the \textbf{frontalisation} of $f$ as the map germ $\tilde{f}:\R^2,0\to\R^3,0$ given by
            $$\tilde{f}(x,y)=(x,y^2,y^3p(x,y^2)).$$
    \end{dfn}
    \begin{rmk} \label{rmk:NormalFrontalisation}
        Indeed, $\tilde{f}(x,y)$ is frontal since it admits a smooth unit normal vector field $\nu:\R^2,0\to S^2$;
            $$\nu(x,y) = \frac{\qty(-2\pardiff{p(x,y^2)}{x}, -3p(x,y^2)y-\pardiff{p(x,y^2)}{y}, 2)}{\sqrt{\qty(2\pardiff{p(x,y^2)}{x})^2+(3p(x,y^2)y-\pardiff{p(x,y^2)}{y})^2 +4}}.$$
    \end{rmk}

    Saji gave criteria for the frontalisation of $S_k^\pm$ singularity \cite{SSk}. Since he calls this singularitiy a cuspidal $S_k$ singularity, we call the frontalisation of fold type-map germs in Table. \ref{tab:MondSing} \textbf{cuspidal Mond singularities}. The following Table \ref{tab:frontalisation} listed frontalisation of $\mathcal{A}$-simple fold-map without $H_k$ singularities. In section \ref{sec:adjacency}, we prove cuspidal Mond singularities in Table. \ref{tab:frontalisation} are simple as frontal.

    \begin{table}[h!]
        \centering
        \begin{tabular}{c|ccc}\hline
            Fold type Germs &  Flontalised & Notes \\\hline
            $S_0$\ \ \ $(x,y^2,yx)$ & cuspidal $S_0$\ \ \  $(x,y^2,y^3x)$ \\
            $S_k$\ \ \ $(x,y^2,y(y^2+x^{k+1}))$ & $cS_k$\ \ \ $(x,y^2,y^3(y^2+x^{k+1}))$ & ($k\geq 1$) \\
            $B_k$\ \ \ $(x,y^2,y(y^{2k}+x^2))$ & $cB_k$\ \ \ $(x,y^2,y^3(y^{2k}+x^2))$ & ($k\geq 2$) \\
            $C_k$\ \ \ $(x,y^2,y(xy^{2}+x^k))$ & $cC_k$\ \ \ $(x,y^2,y^3(xy^{2}+x^k))$ & ($k\geq 3$) \\
            $F_4$\ \ \ $(x,y^2,y(x^3+y^4))$ & $cF_4$\ \ \ $(x,y^2,y^3(x^3+y^4))$ &  \\
        \end{tabular}
        \caption{Frontalisation of $\mathcal{A}$-simple fold maps.}
        \label{tab:frontalisation}
    \end{table}

    \begin{fact}[\cite{SSk}, Theorem 3.2] \label{fact:cSk}
        Let $f:\R^2,0\to\R^3,0$ be a frontal, $S(f)$ be the singular locus in the source parameterised $\gamma:\R,0\to\R^2,0$, $\eta$ be null vector field, and fix a representative $\nu$ of the normal vector of $f$. The map germ $f$ at $0$ is $\mathcal{A}$ equivalent to the cuspidal $S_{k-1}^\pm$ singularity ($k\geq2$) if and only if the following (a)-(d) hold:
        \begin{itemize}
            \item[(a)] $0$ is a non degenerate singular point and the null vector is transverse to $S(f)$ at $0$.
            \item[(b)] There exists a curve $c:(-\varepsilon,\varepsilon),0\to\R^2,0$ such that $c'(0)$ is parallel to $\eta(0)$, $\hat{c}_0'=0$, $\hat{c}_0''\not=0$ and there exists $l$ satisfying $\hat{c}_0'''=l\hat{c}_0''$ and $a:=\det (\hat{\gamma}',\hat{c}'',3\hat{c}^{(5)}-10l\hat{c}^{(4)})(0)\not=0$, where $\hat{c}=f\circ c$ and $\hat{\gamma}=f\circ \gamma$.
            \item[(c)] $\psi(0)=\psi'(0)=\cdots=\psi^{(k-1)}(0)=0$ and $b:=\psi^{(k)}(0)\not=0$, where $\psi$ is the function defined by
                $$\psi(t):=\det\qty(\frac{df\circ\gamma}{dt}(t),\nu\circ\gamma(t),d\nu_{\gamma(t)}(\eta(t)))\ \ \ \text{for $t\in(-\varepsilon,\varepsilon)$.}$$
            \item[(d)] If $k$ is even, sign $\pm$ of cuspidal $S_{k-1}^\pm$ singularities coincides with the sign of the product 
                $$ab=\det (\hat{\gamma}',\hat{c}'',3\hat{c}^{(5)}-10l\hat{c}^{(4)})(0)\cdot \psi^{(k)}(0).$$
            Here, we choose $\eta$ and $t$ so that $c'(0)$ points the same direction as the null vector $\eta(0)$ and that $(\gamma',\eta)(0)$ is positively oriented.
        \end{itemize}
    \end{fact}

    \begin{prop} \label{prop:frontalAKeq}
        Two frontal germs 
            $$f_1(x,y):=(x,y^2,y^3p_1(x,y^2)),\ \ \ \text{and}\ \ \ f_2(x,y):=(x,y^2,y^3p_2(x,y^2)),$$
        where $p_1,p_2\not\in(\mathfrak{m}_2^T)^\infty$ are $\mathcal{A}$-equivalent if and only if the function germs $p_1(x,y^2)$ and $p_2(x,y^2)$ are $\mathcal{K}^T$-equivalent.
    \end{prop}
    \begin{proof}
        Set $\hat{p}_i=y^2p_i$ for $i=1,2$. By Proposition. \ref{prop:AKeq}, $\hat{p}_1(x,y^2)$ is $\mathcal{K}^T$-equivalent to $\hat{p}_2(x,y^2)$. Moreover, $p_1(x,y^2)$ is $\mathcal{K}^T$-equivalent to $p_2(x,y^2)$ if and only if $\hat{p}_1(x,y^2)$ is $\mathcal{K}^T$-equivalent to $\hat{p}_2(x,y^2)$, because there exists a unit $u(x,y^2)\in\mathcal{O}_2^T\backslash\mathfrak{m}_2^T$ and a diffeomorphism $\varphi(x,y^2) = (r(x,y^2),ys(x,y^2))\in \Diff(\R^2)^T$ such that
            $$u(x,y^2)\hat{p}_1(r(x,y^2),y^2s(x,y^2)^2) = \hat{p}_2(x,y^2)$$
            $$\Leftrightarrow\ \ \ u(x,y^2)p_1(r(x,y^2),y^2s(x,y^2)^2)\cdot y^2s(x,y^2)^2 = y^2p_2(x,y^2)$$
            $$\Leftrightarrow\ \ \ u(x,y^2)p_1(r(x,y^2),y^2s(x,y^2)^2)\cdot s(x,y^2)^2 = p_2(x,y^2)$$
    \end{proof}

    \begin{cor}
        Let Two frontal germs $f_1(x,y)$ and $f_2(x,y)$ be
            $$(x,y^2,yp_1(x,y^2)),\ \ \ \text{and}\ \ \ (x,y^2,yp_2(x,y^2)),$$
        where $p_1,p_2\not\in(\mathfrak{m}_2^T)^\infty$, and $\tilde{f}_1(x,y)$ and $\tilde{f}_2(x,y)$ be their frontalisations, respectively. The followings are equivalent. 
        \begin{itemize}
            \item $p_1(x,y^2)$ and $p_2(x,y^2)$ are $\mathcal{K}^T$-equivalent.
            \item $f_1(x,y)$ and $f_2(x,y)$ are $\mathcal{A}$-equivalent.
            \item $\tilde{f}_1(x,y)$ and $\tilde{f}_2(x,y)$ are $\mathcal{A}$-equivalent.
        \end{itemize}
        
    \end{cor}

\section{Criteria of cuspidal Mond singularities}\label{sec:wholeCriteria}
    \subsection{Reduction to fold type map germ via $\mathcal{A}$-equivalence} \label{sec:ReductionFukui}
    We consider a map-germ $f:\R^2,0\to\R^3,0$ parameterized by Fukui frame. Hance $f$ has singularity along the regular curve $\gamma$. Since the singular locus $\gamma(s) = \bm{t}(0)s+O^2(s)=\bm{a}_1(0)s+O^2(s)$,
        $$f=\bm{a}_1(0)s + a \bm{a}_2 + b\bm{a}_3 + O^2(s) = (\bm{a}_1(0),\bm{a}_2,\bm{a}_3)\vecTri{s}{a(s,t)}{b(s,t)} + O^2(s).$$
    The invert of $(\bm{a}_1(0),\bm{a}_2,\bm{a}_3)$ exists in a neighborhood of the origin because 
        $$\det (\bm{a}_1(0),\bm{a}_2(0),\bm{a}_3(0))=1\not=0,$$
    as $\qty{\bm{a}_1,\bm{a}_2,\bm{a}_3}$ is an orthogonal unit basis. Thus,
        $$(\bm{a}_1(0),\bm{a}_2,\bm{a}_3)^{-1}\vecTri{X}{Y}{Z}\circ f=\vecTri{s}{a(s,t)}{b(s,t)} + O^2(s)$$
    via the diffeomorphism $\R^3\ni(X,Y,Z)\mapsto\qty{\bm{a}_1(0),\bm{a}_2(X),\bm{a}_3(X)}(X,Y,Z)^t\in\R^3$. We denote $(X,Y,Z)\mapsto(\bm{a}_1(0),\bm{a}_2(X),\bm{a}_3(X))^{-1}(X,Y,Z)^t$ by $A$. Moreover, let $(\theta_1(s),\theta_2(s),\theta_3(s))\in(\mathfrak{m}_1^2)^{\oplus3}$ denote the terms of order at least two in $s$ of $A\circ f$. Since 
        $$\overline{\Psi}:\R^3,0\to\R^3,0,\ \ \ (X,Y,Z)\mapsto(X-\theta_1(X),Y-\theta_2(X),Z-\theta_3(X))$$
    is a diffeomorphism, $f$ is $\mathcal{A}$-equivalent, in particular $\mathcal{L}$-equivalent, to $(s,a(s,t),b(s,t))$ i.e., $\overline{\Psi}\circ A \circ f=(s,a(s,t),b(s,t))$.
    
    By the inverse function theorem, We can solve 
        $$y^2=a(s,t) = t^2/2!+a_4t^4/4!+a_5t^5/5!+O^6(t)$$
    for $t$ in terms of $y$. Setting 
        $$t=y_1y+y_2y^2/2!+y_3y^3/3!+y_4y^4/4! + O^5(y)$$
    and determining the coefficients $y_i$ by the method of undetermined coefficients, we obtain:
        {\small $$\begin{array}{rcl}
            y &=& \D \frac{t}{\sqrt{2}}\sqrt{1+2a_4t^2/4!+2a_5t^3/5!+O^4(t)} \ =\ \D \frac{t}{\sqrt{2}}\qty(1+\frac{a_4}{4!}t^2+\frac{a_5}{5!}t^3+O^3(t)) \\
            &=& \D \frac{1}{\sqrt{2}}\Big[(y_1y+y_2y^2/2!+y_3y^3/3!+y_4y^4/4! + O^5(y))\\
            &&\hspace{3em} +\frac{a_4}{4!}(y_1y+y_2y^2/2!+y_3y^3/3!+y_4y^4/4! + O^5(y))^3 \\
            &&\hspace{6em} +\frac{a_5}{5!}(y_1y+y_2y^2/2!+y_3y^3/3!+y_4y^4/4! + O^5(y))^4+O^5(y)\Big]\\
            &=& \D \frac{1}{\sqrt{2}}\qty(y_1y + y_2\frac{y^2}{2!} + \qty(\frac{y_3}{3!}+\frac{a_4}{4!}y_1^3)y^3 + \qty(\frac{y_4}{4!}+\frac{a_4}{4!}\times 3y_1^2\frac{y_2}{2!}+\frac{a_5}{5!}y_1^4)y^4 + O^5(y)).
        \end{array}$$}
    Consequently, we have 
        $$y_1=\sqrt{2},\ \ \ y_2=0,\ \ \ y_3=-\frac{a_4\sqrt{2}}{2},\ \ \ \text{and}\ \ \ y_4=-\frac{4}{5}a_5,$$
    that is:
        $$t=\sqrt{2}\qty(y-\frac{a_4}{2\times3!}y^3-\frac{2a_5\sqrt2}{5\times 4!}y^4+O^5(y)).$$
    Under the diffeomorphism $\varphi_1:(s,t)\mapsto(s,y(s,t))$, the coordinates transform as follows.
        \begin{equation}\label{eq:2jet}
            \begin{split}
                (A\circ f)\ \circ & \ \varphi_1^{-1}(s,y) \ =\  \qty(s,y^2,\sum_{i=3}^m b_i(s) \frac{\sqrt{2}^i\qty(y-\frac{a_4}{2\times3!}y^3 + O^4(y))^i}{i!} + O^m(y)) \\
                &= \ \qty(s,y^2,y^3\qty(\sum_{i=3}^m b_i(s) \frac{\sqrt{2}^i\qty(1-\frac{a_4}{2\times3!}y^2 + O^3(y))^i}{i!}y^{i-3} + O^{m-3}(y))) \\
                &=:\  (s,y^2,y^3\tilde{p}(s,y))
            \end{split}
        \end{equation}
    Denote the odd part in $y$ of the third component of $(\overline{\Psi}\circ A\circ f)\circ\varphi_1^{-1}$ by $y^3p(s,y^2)$. Note that $p(s,y^2)$ is even in $y$. 
        {\small \begin{equation*}
            \begin{split}
                \tilde{p}(x,y) &= \sum_{i=3}^m b_i(s) \frac{\sqrt{2}^i\qty(y_1 + \frac{y_2}{2!}y + \frac{y_3}{3!}y^2 + \frac{y_4}{4!}y^3 + \frac{y_5}{5!}y^4 + O^5(y))^i}{i!}y^{i-3} + O^{m-3}(y) \\
                &= b_3(s) \frac{\sqrt{2}^3}{3!}\qty(1-\frac{a_4}{12}y^2 + \frac{y_3}{3!}y^3 + \frac{y_4}{4!}y^4 + \cdots)^3 \\
                & \hspace{3em} + b_5(s) \frac{\sqrt{2}^5}{5!}\qty(1 - \frac{a_4}{12}y^2 + \frac{y_3}{3!}y^3 + \frac{y_4}{4!}y^4 + \cdots)^5y^2 \\
                & \hspace{6em} + b_7(s) \frac{\sqrt{2}^7}{7!}\qty(1-\frac{a_4}{12}y^2 + \frac{y_3}{3!}y^3 + \frac{y_4}{4!}y^4 + \cdots)^7y^4 + O^5(y)\\
                &= b_3(s) \frac{\sqrt{2}^3}{3!} + \qty{b_3(s) \frac{\sqrt{2}^3}{3!}\times\frac{-3a_4}{12}+b_5(s) \frac{\sqrt{2}^5}{5!}}y^2 + *y^3\\
                &\hspace{3em} + \qty{b_7(s) \frac{\sqrt{2}^7}{7!}+b_5(s) \frac{\sqrt{2}^5}{5!}\times\frac{-5a_4}{12}+b_3(s) \frac{\sqrt{2}^3}{3!}\qty(\frac{3y_4}{4!}-\frac{3a_4^2}{144})}y^4 + O^5(y)
            \end{split} 
        \end{equation*}}
        {\small $$\leadsto\ p(s,y^2) = b_3(s) \frac{\sqrt{2}^3}{3!} + \qty{b_5(s) \frac{\sqrt{2}^5}{5!}+\frac{\sqrt{2}}{16}b_3(s)^3}y^2 + \qty{b_7(s) \frac{\sqrt{2}^7}{7!}+b_3(s)*}y^4 + O^3(y^2)$$}
    Hence, $f$ is $\mathcal{A}$-equivalent to $(s,y^2,y^3p(s,y^2))$ by Proposition \ref{prop:2jet}.  Proposition \ref{prop:frontalAKeq} leads to the next Theorem.

    \begin{thm}\label{thm:cMStoKT}
        A map $f:\R^2,0\to\R^3,0$ parameterized by Fukui frame is $\mathcal{A}$-equivalent to cuspidal Mond singularity in Table \ref{tab:cMStoKT} if and only if $p(s,y^2)$ is $\mathcal{K}^T$-equivalent to the cprresponding singularity in  Table \ref{tab:cMStoKT}.
            \begin{table}[h!]
                \centering
                \begin{tabular}{cc|cc}
                    Name of $p(x,y^2)$ & Germ of $p(x,y^2)$ & Name of $f(x,y)$ & Germ of $f(x,y)$\\ \hline
                    regular & $x$ & $cS_0$ or cCC & $(x,y^2,y^3\cdot x)$\\
                    $S_k^\pm$ $(k\geq1)$ & $y^2\pm x^{k+1}$ & $cS_k^\pm$ & $(x,y^2,y^3\cdot (y^2\pm x^{k+1}))$\\
                    $T_k^\pm(B_k^\pm)$ $(k\geq2)$ & $y^{2k}\pm x^2$ & $cB_k^\pm$ & $(x,y^2,y^3\cdot (y^{2k}\pm x^2))$\\
                    $D_k^\pm(C_k^\pm)$ $(k\geq3)$ & $xy^2\pm x^k$ & $cC_k^\pm$ & $(x,y^2,y^3\cdot (xy^2\pm x^k))$\\
                    $E_6(F_4)$ & $x^3+y^4$ & $cF_4$ & $(x,y^2,y^3\cdot (x^3+y^4))$\\
                \end{tabular}
                \caption{$\mathcal{K}^T$ simple orbits and cuspidal Mond singularities.}
                \label{tab:cMStoKT}
            \end{table}
    \end{thm}


\subsection{Criteria of cuspidal Mond singularities}\label{sec:Criteria}
    Some criteria for cuspidal Mond singularities are well known, for example, Facts \ref{fact:INV}, \ref{fact:cS1}, and \ref{fact:cSk}. In this section, we obtain generalized criteria for cuspidal Mond singularities via Fukui frame. More concretely, using Theorem \ref{thm:cMStoKT}, we show that the third component in \eqref{eq:2jet} corresponds to a $\mathcal{K}^T$-simple orbit in Table \ref{tab:KTorbits}. We refer to Propositions 9.2.13, and \cite{dJP} for characterization on functions.
    
    \begin{thm}\label{thm:CriteriCE}
        A map-germ $f:\R^2,0\to\R^3,0$ parametrized by the Fukui frame is $\mathcal{A}$-equivalent to a cuspidal edge if and only if $b_{03}\not=0$.
    \end{thm}
    \begin{proof}
        The constant term of $p(s,y^2)$ dose not vanished if and only if $b_{03}\not=0$ since
            $$p(0,0) = \left.b_3(s)\right|_{s=0} = b_{03}\frac{\sqrt2^3}{3!}.$$
        Then there exists a diffeomorphism $\varphi_0:\R^2,0\to\R^2,0$ such that $(s,y)\mapsto(s,y\sqrt[3]{p(s,y^2)})$, and a diffeomorphism $\psi_0$ such that $(X,Y,Z)\mapsto (X,Y\sqrt[3]{p(X,Y)}^2,Z)$ since
            $$\det J_{\varphi_0}(0,0) = \det \left.\qty(\begin{matrix}
                1 & y\times O^1(s,y) \\ 0 &\sqrt[3]{p(s,y^2)} + O^1(s,y)
            \end{matrix})\right|_{(s,y)=(0,0)} = \sqrt[3]{p(0,0)},$$
            $$\det J_{\psi_0}(0,0,0) = \det \left.\qty(\begin{matrix}
                1 & O^1(X,Y) & 0 \\ 0 & \sqrt[3]{p(X,Y)}^2 + y\times O^1(X,Y) & 0 \\ 0 & 0 & 1 
            \end{matrix})\right|_{(X,Y,X)=(0,0,0)} = \sqrt[3]{p(0,0)}^2.$$
        Therefore, 
            $$\vecTri{s}{y^2}{y^3}\circ\varphi_0 = \vecTri{s}{y^2\sqrt[3]{p(s,y^2)}^2}{y^3p(s,y^2)} = \psi_0\circ\vecTri{s}{y^2}{y^3p(s,y^2)}.$$
    \end{proof}
    
    \begin{thm}\label{thm:CriteriaCCC}
        A map-germ $f:\R^2,0\to\R^3,0$ parametrized by the Fukui frame is $\mathcal{A}$-equivalent to a cuspidal cross cap if and only if $b_{03}=0$ and $b_{13}\not=0$.
    \end{thm}
    \begin{proof}
        The constant term of $p(s,y^2)$ vanishes, and the linear term dose not vanish since
            $$p(s,y^2) = b_{03} + \frac{b_{13}}{1!}\frac{\sqrt{2}^3}{3!}s + O^2(s,y).$$
        Thus, there exists a solution with respect to $s$ for $h(s,y^2)=x$ due to the implicit function theorem. We denote this solution by $\varphi^{(1)}_1(x,y^2)$, and a diffeomorphism $\varphi_1=(\varphi^{(1)}_1, \varphi^{(2)}_2)$ in $\Diff(\R^2)^T$ by $(\varphi^{(1)}_1, y)$. Therefore,
            $$p\circ\varphi_1\circ h = p\circ h \circ\varphi_1 = p(\varphi^{(1)}_1,y^2)=x.$$
    \end{proof}
    
    \begin{thm}\label{thm:CriteriaCSk}
        A map-germ $f:\R^2,0\to\R^3,0$ parametrized by the Fukui frame is $\mathcal{A}$-equivalent to a cuspidal $S^\pm_k$ if and only if $b_{03}=\cdots =b_{k,3}=0$ and $\pm b_{k+1,3}b_{05}>0$.
    \end{thm}
    \begin{proof}
        By Theorem \ref{thm:cMStoKT}, it suffices to show that $h^*p$ is $\mathcal{K}^T$ equivalent to $\pm s^{k+1}+y^2$. If $b_{03}=\cdots =b_{k,3}=0$ and $b_{k+1,3}b_{05}\not=0$,
            $$p(s,y^2) = b_{05} \qty[\frac{b_{k+1,3}}{b_{05}}s^{k+1}\qty{\frac{\sqrt{2}^k}{k!} + O^{1}(s)} + y^2\qty{ \frac{\sqrt{2}^5}{5!} + O^1(y^2)}].$$
        Then, there exists a diffeomorphism $\varphi_2=(\varphi_2^{(1)},\varphi_2^{(2)}):\R^2,0\mapsto\R^2,0$ in $\mathrm{Diff}^T(\R^2)$ such that
            \begin{equation*}
                \begin{split}
                    \varphi_2^{(1)}(s,y) &= s\sqrt[k]{\qty|\frac{b_{k+1,3}}{b_{05}}|}\sqrt[k]{\frac{\sqrt{2}^k}{k!} + O^{1}(s)}
                \end{split}
            \end{equation*}
            \begin{equation*}
                \begin{split}
                    \varphi_2^{(2)}(s,y) &= \qty(y\sqrt{ \frac{\sqrt{2}^5}{5!} + O^1(s)O^1(y^2)})\circ(\varphi_2^{(1)}(s,y^2),y)
                \end{split}
            \end{equation*}
        This is because there are linear term of the coordinate changing $\varphi_2$, and
            $$\varphi_2\circ T = (\varphi_2^{(1)}\circ T, \varphi_2^{(1)}\circ T) = \qty(\varphi_2^{(1)}, -y\qty{\sqrt{\frac{\sqrt{2}^5}{5!}} + O^1(s)O^1(y^2)})= T\circ\varphi_2,$$
        where $T(x,y)=(x,-y)$ defined in the section \ref{sec:Keq}. Thus, $p(x,y^2)$ is $\mathcal{K}^T$-equivalent to $\pm x^{k+1}+y^2$ whose sign corresponds to $b_{k+1,k}b_{05}$ since
            $$\pm x^{k+1}+y^2 = b_{05}\cdot h^*p\circ\varphi_2^{-1}.$$
    \end{proof}

    \begin{thm}\label{thm:CriteriaCCk}
        A map-germ $f:\R^2,0\to\R^3,0$ parametrized by the Fukui frame is $\mathcal{A}$-equivalent to a cuspidal $C_k^\pm$ if and only if $b_{03}=\cdots =b_{k-1,3}=b_{05}=0$ and $\pm b_{k,3}b_{15}>0$.
    \end{thm}
    \begin{proof}
        By Theorem \ref{thm:cMStoKT}, it suffices to show that $h^*p$ is $\mathcal{K}^T$-equivalent to $\pm s^k + sy^2$. If $b_{03}=\cdots =b_{k-1,3}=b_{05}=0$ and $b_{k,3}b_{15}\not=0$,
            $$p(s,y^2) = b_{15}\qty[\frac{b_{k,3}}{b_{15}}s^k\qty{\frac{\sqrt{2}^k}{k!}+O^1(s)} + \qty{\qty(s+O^2(s)) \frac{\sqrt{2}^5}{5!}y^2 + O^1(s)O^2(y^2)}].$$
        We denote $\frac{b_{k,3}}{b_{15}}s^k\qty{\frac{\sqrt{2}^k}{k!}} + \qty{\qty(s \frac{\sqrt{2}^5}{5!}y^2)}$ by $q(x,y^2)$, then since 
            $$j^3q(x,y^2) = \mathrm{sgn}(b_{k,3}b_{15})s^k\times const.+sy^2\times const.,$$
        $q(x,y^2)$ is $\mathcal{R}$-equivalent to $\mathrm{sgn}(b_{k,3}b_{15})x^k +xy^2$. The corresponding diffeomorphism $\varphi$ commutes with $T(x,y)=(x,-y)$ since
            \begin{equation*}
                \begin{split}
                    h^*q\circ T\circ\varphi &= h^*q\circ \varphi \ =\ \mathrm{sgn}(b_{k,3}b_{15})x^k+xy^2 \\
                    &= (\mathrm{sgn}(b_{k,3}b_{15})x^k+xy^2)\circ T \ =\ h^*q\circ \varphi\circ T.
                \end{split}
            \end{equation*}    
        Note that $h^*q$ is odd with respect to $y$. Thus, $p(x,y^2)$ is $\mathcal{K}^T$-equivalent to ${\mathrm{sgn}(b_{13}b_{15})x^k+xy^2}$.
        
    \end{proof}

    \begin{thm}\label{thm:CriteriaCF4}
        A map-germ $f:\R^2,0\to\R^3,0$ parametrized by the Fukui frame is $\mathcal{A}$-equivalent to a cuspidal $F_4$ singularity if and only if $b_{03}=b_{13}=b_{23}=0$, $b_{05}=b_{15}=0$ and $b_{33}b_{07}\not=0$.
    \end{thm}
    \begin{proof}
        By Theorem \ref{thm:cMStoKT}, it suffices to show that $h^*p$ is $\mathcal{K}^T$-equivalent to $s^3+y^4$. If $b_{03}=b_{13}=b_{23}=0$, $b_{05}=b_{15}=0$ and $b_{33}b_{07}\not=0$,
            {\small $$p(s,y^2) = \frac{\sqrt{2}^3}{3!}\frac{b_{33}}{3!}s^3+O^4(s) + \qty{b_{25}\frac{s^2}{2!} \frac{\sqrt{2}^5}{5!}+O^3(s)}y^2 + \qty{b_{07}(s) \frac{\sqrt{2}^7}{7!}+O^1(s)}y^4 +O^3(y^2).$$}
        Since $j^3p(s,y^2)=s^3$, $h^*p$ is $\mathcal{R}$-equivalent to $x^3+y^4$, $x^3+xy^3$, $x^3+y^5$, or a function lying in the ideal $(x,y^2)^3$. Since a $y^4$ term appears in $p(s,y^2)$, $p(x,y^2)$ does not lie in the ideal $\langles{x,y^2}^3$. The cases $E_7$ and $E_8$ are excluded because $h^*p$ is even with respect to $y$, and hence $h^*p$ is $\mathcal{K}^T$-equivalent to $x^3+y^4$.
    \end{proof}
    
    \begin{thm}\label{thm:CriteriaCBk}
        A map-germ $f:\R^2,0\to\R^3,0$ parametrized by the Fukui frame is $\mathcal{A}$-equivalent to a cuspidal $B_k^\pm$ if and only if $\xi_1=\cdots=\xi_{k-1}=0$ and $\pm b_{23}\xi_{k}>0$, where 
            $$\xi_{k}=\left.p_{2k}\right|_{s=0}-\frac{1}{2\left.\pardiff{^2p_{0}}{s^2}\right|_{s=0}}\qty(\left.\pardiff{p_{2(k-1)}}{s}\right|_{s=0})^2$$
        and
            $$p_{2k} = \sum_{i=3}^k\frac{b_i(s)\sqrt2^i}{i!}\sum_{\scriptsize \begin{array}{c}
                \langles{J_i,w_i}=2k,\\  J_i\ni j_l\geq3
            \end{array}}\frac{i!}{j_1!\cdots j_i!}\qty(\frac{y_{1}}{1!})^{j_1}\cdots\qty(\frac{y_{i}}{i!})^{j_i},$$
        where $J_i=(j_1,\cdots,j_i)$, $w_i=(1,2,\cdots,i)$.
        In particular, $\xi_1=b_{05}$, and $\xi_2=20b_{07}b_{23}-21b_{15}^2$.
    \end{thm}
    \begin{proof}
        By Theorem \ref{thm:cMStoKT}, it suffices to that show $h^*p$ is $\mathcal{K}^T$ equivalent to $x^2+y^{2k}$. 
        
        First, we assume $b_{03}=b_{13}=b_{05}=0$, $b_{23}\not=0$ since $p(s,y^2)$ has a corank 1 singularity. In fact,
            $$j^2p(s,y^2) = \frac{b_{23}}{2!}s^2\times\frac{\sqrt{2}^3}{3!} + b_{05}\frac{\sqrt2^5}{5!} = \frac{b_{23}}{2!}s^2\times\frac{\sqrt{2}^3}{3!}.$$
        Since the determinacy of $x^2+y^4$ in the function ring $\mathcal{O}_2$ is 4-degree,
            {\small \begin{equation*}
                \begin{split}
                    j^4p(s,y^2) &= b_{23}s^2(1+*s+*s^2) + \frac{\sqrt2^5}{5!}\qty(b_{15}s+b_{25}\frac{s^2}{2!})y^2 + b_{07}\frac{\sqrt2^7}{7!}y^4\\
                    &= *s^3+*s^4+*s^2y^2 + \frac{b_{23}\sqrt2}{3!}s^2 + \frac{\sqrt2^5}{5!}b_{15}sy^2 + b_{07}\frac{\sqrt2^7}{7!}y^4\\
                    &= *s^3+*s^4+*s^2y^2 + \frac{b_{23}\sqrt2}{3!}\qty(s+\frac{\frac{b_{15}\sqrt2^5}{5!}}{2\frac{b_{23}\sqrt2}{3!}}y^2)^2 + \qty{b_{07}\frac{\sqrt2^7}{7!} - \frac{b_{23}\sqrt2}{3!}\times\qty(\frac{\frac{b_{15}\sqrt2^5}{5!}}{2\frac{b_{23}\sqrt2}{3!}})^2}y^4
                \end{split}
            \end{equation*}}
        The coefficient of $y^4$ is as follows:
            \begin{equation*}
                \begin{split}
                    b_{07}\frac{\sqrt2^7}{7!} - \frac{b_{23}\sqrt2}{3!}\times\qty(\frac{\frac{b_{15}\sqrt2^5}{5!}}{2\frac{b_{23}\sqrt2}{3!}})^2 &= b_{07}\frac{\sqrt2^7}{7!} - \frac{b_{15}^2\sqrt2}{b_{23}\times5\times4\times5\times3!} \\
                    &= \frac{\sqrt2}{5!}\qty(\frac{8b_{07}}{7\times6}-\frac{b_{15}^2}{5b_{23}})\\
                    &= \frac{\sqrt2}{5!}\times\frac{2(20b_{07}b_{23}-21b_{15})}{210b_{23}}.
                \end{split}
            \end{equation*}
        We compose the diffeomorphism $(s,y)\mapsto\qty(s+\frac{\frac{b_{15}\sqrt2^5}{5!}}{2\frac{b_{23}\sqrt2}{3!}}y^2,y)$ to $j^4p(s,y^2)$, then $j^4p(s,y^2)$ is $\mathcal{R}^T$-equivalent to $x^2+y^4$ if $20b_{07}b_{23}-21b_{15}^2\not=0$ since $*s^3+*s^4+*s^2y^2$ are vanished by coordinate change.

        We set $\xi_1=b_{05}$, $\xi_2=20b_{07}b_{23}-21b_{15}^2$. Next, we assume $p(x,y^2)$ is $\mathcal{R}^T$-euivalent to
            $$b_{23}s^2+\xi_1y^2+\xi_2y^4+\cdots+\xi_{k}y^{2(k)},$$
        then, $f$ is $\mathcal{A}$-equivalent to cuspidal $B_k^\pm$-singularity if and only if 
            $$\xi_1=\cdots=\xi_{k-1}=0,\ \ \ \text{and}\ \ \ \pm b_{23}\xi_{k}>0.$$
        If $p(x,y^2)$ is denoted by $\sum_{ij} p_{i,2j}s^iy^{2j}+O^k(x,y^2)$,
            $$\xi_{k}=p_{0,2k}-p_{20}\qty(\frac{p_{1,2(k-1)}}{2p_{20}})^2$$
        inductively with respect to $k$ since terms $O^2(s)O^2(y^2)$ and $O^2(s)$ are eliminated by coordinate change. Thus, we need compute $p_{i,2j}$. We denote $p(s,y^2)$ by $\sum_{2l} p_{2l}y^{2l}/(2l)!$, then
            $$p_{2(k+1)} = \sum_{i=3}^k\frac{b_i(s)\sqrt2^i}{i!}\sum_{\scriptsize \begin{array}{c}
                \langles{J_i,w_i}=2(k+1),\\  J_i\ni j_l\geq3
            \end{array}}\frac{i!}{j_1!\cdots j_i!}\qty(\frac{y_{1}}{1!})^{j_1}\cdots\qty(\frac{y_{i}}{i!})^{j_i},$$
        where $J_i=(j_1,\cdots,j_i)$, $w_i=(1,2,\cdots,i)$. We obtain the following:
            $$0!p_{0,2k}=\left.p_{2k}\right|_{s=0},\ \ \ 1!p_{1,2(k-1)}=\left.\pardiff{p_{2(k-1)}}{s}\right|_{s=0},\ \ \ \text{and}\ \ \  2!p_{20}=\left.\pardiff{^2p_{0}}{s^2}\right|_{s=0}$$
    \end{proof}

    \begin{table}[h!]
        \centering
        {\begin{tabular}{ccl}
             Name & Germ & Criteria \\ \hline
             $cE$ & $(x,y^2,y^3)$ & $b_{03}\not=0$\\ 
             $cCC$ & $(x,y^2,y^3(x))$ & $b_{03}=0$, $b_{13}\not=0$\\
             $cS_k^\pm$ ($k\geq1$) & $(x,y^2,y^3(x^{k+1}+y^2))$ & $b_{03}=\cdots =b_{k,3}=0,\ \pm b_{k+1,3}b_{05}>0$\\ 
             $cB_2^\pm$ & $(x,y^2,y^3(x^2+y^{4}))$ & $b_{03}=b_{13}=b_{05}=0$, $\pm b_{23}(20b_{07}b_{23}-21b_{15}^2)>0$\\ 
             $cB_k^\pm$ ($k\geq2$) & $(x,y^2,y^3(x^2+y^{2k}))$ & $b_{03}=b_{13}=\xi_1=\cdots=\xi_{k-1}=0$, $\pm b_{23}\xi_{k}>0$\\ 
             $cC_k^\pm$ ($k\geq3$) & $(x,y^2,y^3(x^k+xy^2))$ & $b_{03}=\cdots =b_{k-1,3}=b_{05}=0,\ \pm b_{k,3}b_{15}>0$\\ 
             $cF_4$ & $(x,y^2,y^3(x^3+y^4))$ & $b_{03}=b_{13}=b_{23}=b_{05}=b_{15}=0$, $b_{33}b_{07}\not=0$ \\ 
        \end{tabular}}
        \caption{Summary of cuspidal Mond singularities' criteria.}
        \label{tab:criteria}
    \end{table}

\section{Adjacency of cuspidal Mond singularities} \label{sec:adjacency}
        We often refer to an element of the $\mathcal{A}$-orbit of a map germ (under the action of diffeomorphisms) as a singularity at the origin. For instance, a function germ $f:\R\to\R$ has a stable singularity if and only if it lies in the $\mathcal{R}$-orbit of $x^2$. For a parameter $a\in\R$, $x^3+ax^2$ also lies in the $\mathcal{R}$ orbit of $x^2$ when $a\not=0$, whereas at $a=0$, $x^3$ is not a stable singularity. Thus, the $\mathcal{R}$-orbit of $x^2$ is not closed, since a sequence in this orbit can converge to a point outside its interior. We call a singularity lying in the boundary of an orbit a degenerate singularity, and call the inclusion relation of orbit closures adjacency.

    Adjacencies among cuspidal Mond singularities are determined by their criteria to parameterize coefficients $b_{kl}$ of \eqref{eq:FukuiNormalForm}. The following diagram show the adjacency of cuspidal Mond singularities.
        $$\xymatrix@C=50pt{
            cS_0 & cS_1 \ar@{-}[l] & cS_2 \ar@{-}[l] & cS_3 \ar@{-}[l] & cS_4 \ar@{-}[l] & \cdots \ar@{-}[l] \\
            && cB_2 \ar@{-}[ul] & cB_3 \ar@{-}[l] \ar@{-}[ul] & cB_4 \ar@{-}[l] \ar@{-}[ul] & \cdots \ar@{-}[l] \ar@{-}[ul] \\
            &&& cC_3 \ar@{-}[ul] \ar@{-}[uul] & cC_4 \ar@{-}[l] \ar@{-}[ul] \ar@{-}[uul] & \cdots \ar@{-}[l] \ar@{-}[ul] \ar@{-}[uul] \\
            &&&& cF_4 \ar@{-}[lu] 
        }$$

    For example, assume that $f$ has a cuspidal $F_4$ singularity. Then $f$ can be expressed in the Fukui frame with $b_{03}=b_{13}=b_{23}=b_{05}=b_{15}=0$ and $b_{33}b_{07}\neq 0$. Denote a deformation of $f$ by $f_t$ in which $b_{15}$ is perturbed by a small parameter $t$. Thus $f_t$ can acquire a cuspidal $C_3$ singularity, since $b_{03}=b_{13}=b_{23}=b_{05}=0$, $b_{33}\neq 0$, and $b_{15}\neq 0$. In the same way, we may perturb $b_{05}$ or $b_{23}$. In the first case, it follows that $f_t$ cannot have a cuspidal $S_3$ singularity because $b_{33}\neq 0$. In the second case, it follows that $f_t$ cannot have a cuspidal $B_3$ singularity because $\xi_2 = 20b_{07}b_{23}-21b_{15}^2 \neq 0$.

    A frontal map $f$ deforms while preserving the frontal. Usually, one considers deformations preserving $\mathcal{A}$-equivalence. However, since cuspidal Mond singularities, which are not isolated singularity, their $\mathcal{A}$-codimension is not bounded. Thus, we restrict deformation of the csupidal Mond singularity $f$ to frontal.

    \begin{fact}[\cite{JJ}, Proposition 3.4]
        The map-germ $f:\C^2\ni (u,v)\mapsto (u,p(u,v),q(u,v))\in\C^3$ is frontal if and only if either $\partial p/\partial v$ divides $\partial q/\partial v$ or $\partial q/\partial v$ divides $\partial p/\partial v$.
    \end{fact}

    \begin{rmk}\label{rmk:FrontalCondition}
        This map germ $f:\C^2\to\C^3$ is regarded as a real frontal map-germ restricting to the real part. Moreover, the fold-type map-germ $f:\R^2\to\R^3$ is frontal if and only if $y$ divides $\partial p/\partial v$ because $p(u,v)=v^2$.
    \end{rmk}

    \begin{thm}\label{thm:FrontalDeform}
        Let $h^*p$ be in $\mathcal{O}^T_2$ and let $f_t$ be any one parameter frontal deformation of the map germ $(x,y)\mapsto(x,y^2,y^3p(x,y^2))$ with singularity at the origin. Then, there exists a one-parameter family $h^*p_t\in\mathfrak{m}_2^T$ of the function germ $h^*p$ such that $f_t\sim_\mathcal{A}(x,y^2,y^3p_t(x,y^2))$.
    \end{thm}
    \begin{rmk}
        As is well known, if a frontal map germ $f$ is $\mathcal{A}$-equivalent to a map germ $g$, then $g$ is also frontal (see, for example, Corollary 3.3 in \cite{CBO}). Moreover, $(x,y^2,y\times y^2p_t(x,y^3))$ is frontal by Remark \ref{rmk:NormalFrontalisation}.
    \end{rmk}
    \begin{proof}
        By Proposition \ref{prop:Adeform}, there exists a deformation $H(x,y,t)\in\mathfrak{m}_2^T$ of $y^2p(x,y^2)$ such that $f_t$ is $\mathcal{A}$-equivalent to $(x,y^2,yH(x,y,t))$. Since $f_t$ is frontal, $(x,y^2,yH(x,y,t))$ is also frontal, and hence $y$ divides $H(x,y,t)+y\partial H/\partial y$ by Remark \ref{rmk:FrontalCondition}. Therefore, $H(x,y,t)$ can be written in the form $y^2p_t(x,y^2)$ since $H(x,y,t)$ is in $\mathfrak{m}_2^T$.        
    \end{proof}

    Proposition \ref{prop:Adeform} and Theorem \ref{thm:FrontalDeform} lead to the following corollary.

    \begin{cor}
        Let $h^*p\in \mathfrak{m}^T_2$, and $h^*p_t\in \mathfrak{m}_2^T$ be a deformation of $h^*p$. Then, the deformation $(x,y^2,y^3p_t(x,y^2))$ of $(x,y^2,y^3p(x,y^2))$ is obtained as the frontalisation for the deformation $(x,y^2,yp_t(x,y^2))$ of $(x,y^2,yp(x,y^2))$.
    \end{cor}

\begin{figure}[h!]
        \centering
        \includegraphics[width=0.23\linewidth]{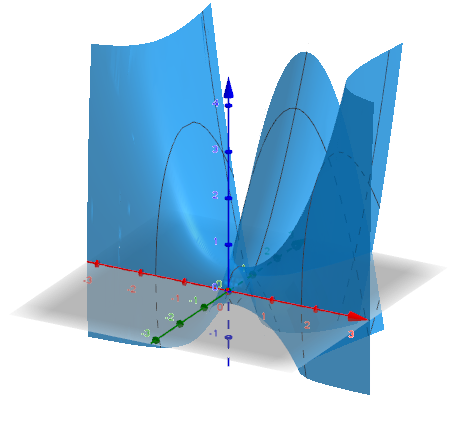}
        \includegraphics[width=0.23\linewidth]{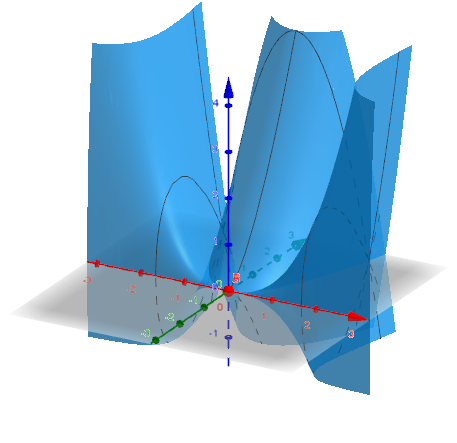}
        \includegraphics[width=0.23\linewidth]{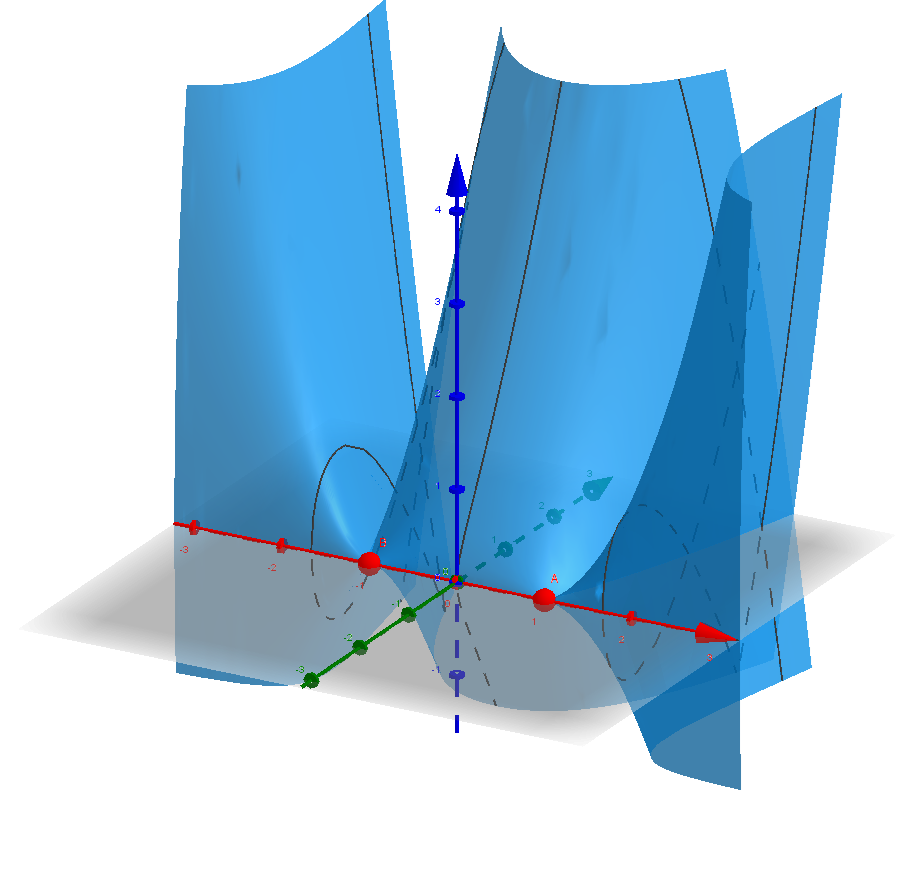}
        \includegraphics[width=0.23\linewidth]{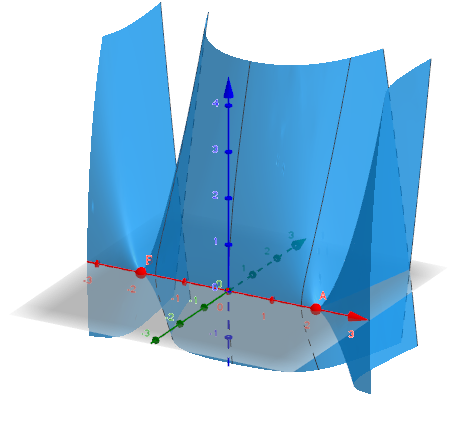}
        \caption{These figures show the cases $t=-1$, $t=0$, $t=1$, and $t=4$. The red points indicate Whitney umbrellas or $S_1^-$ singularity.}
        \label{fig:S1Par}
    \end{figure}

\begin{figure}[h!]
        \centering
        \includegraphics[width=0.23\linewidth]{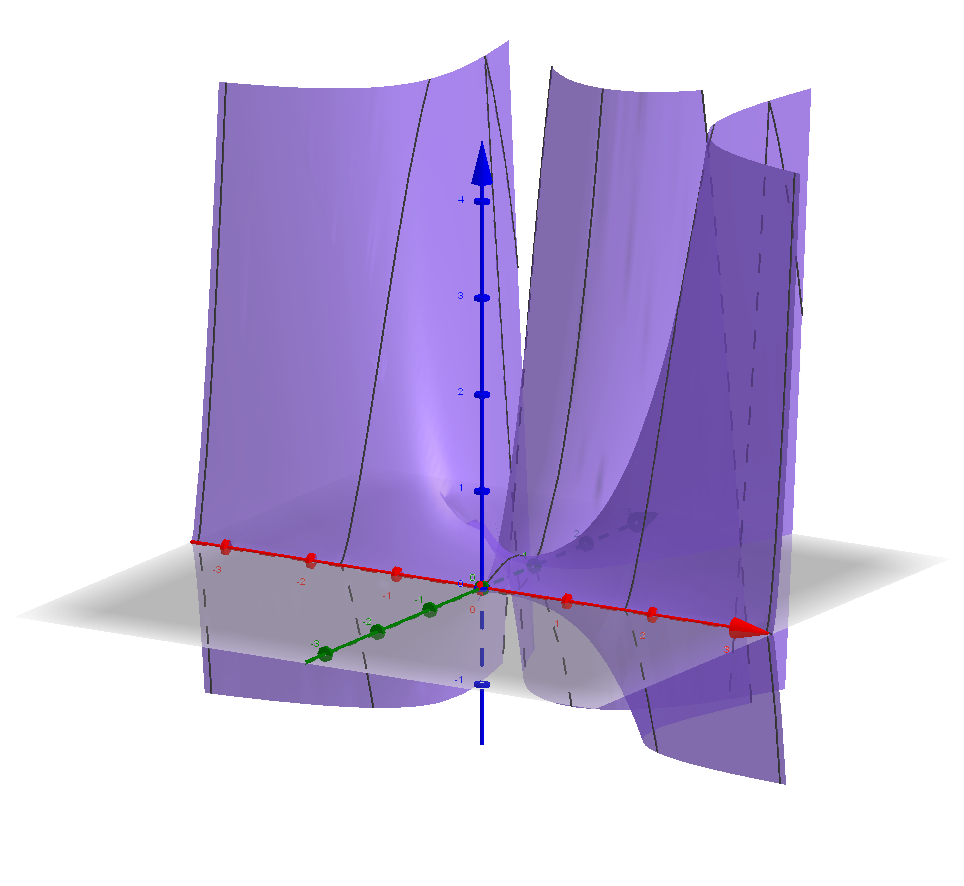}
        \includegraphics[width=0.23\linewidth]{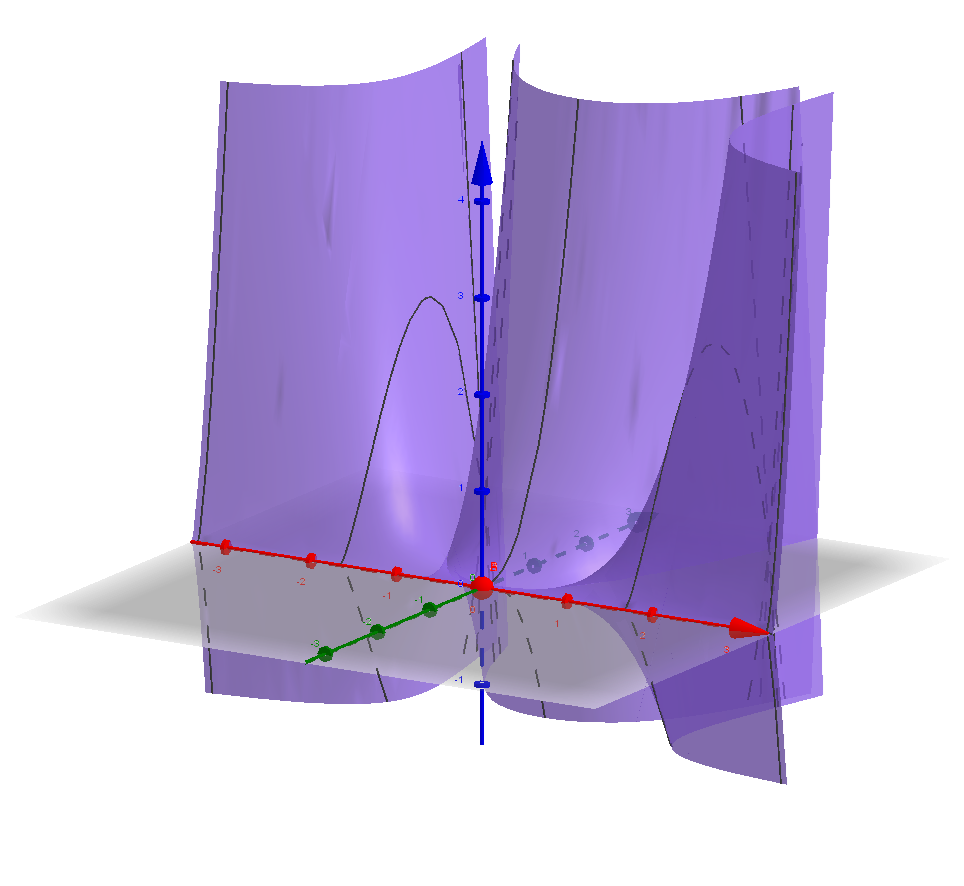}
        \includegraphics[width=0.23\linewidth]{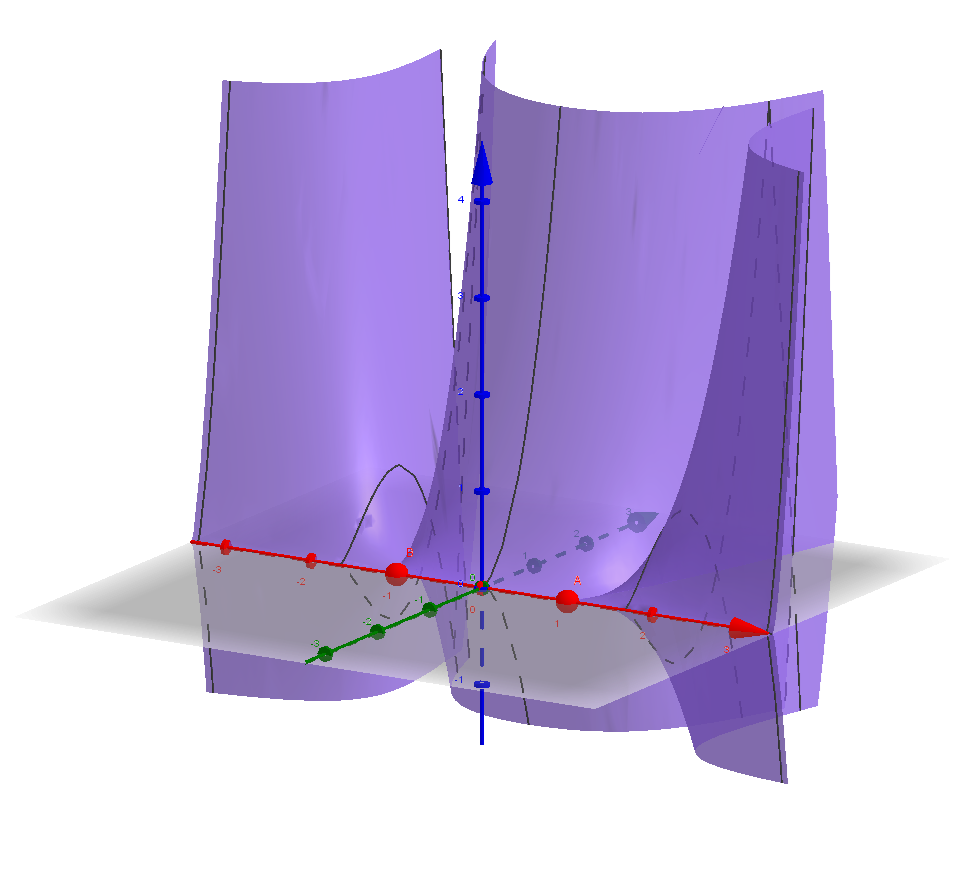}
        \includegraphics[width=0.23\linewidth]{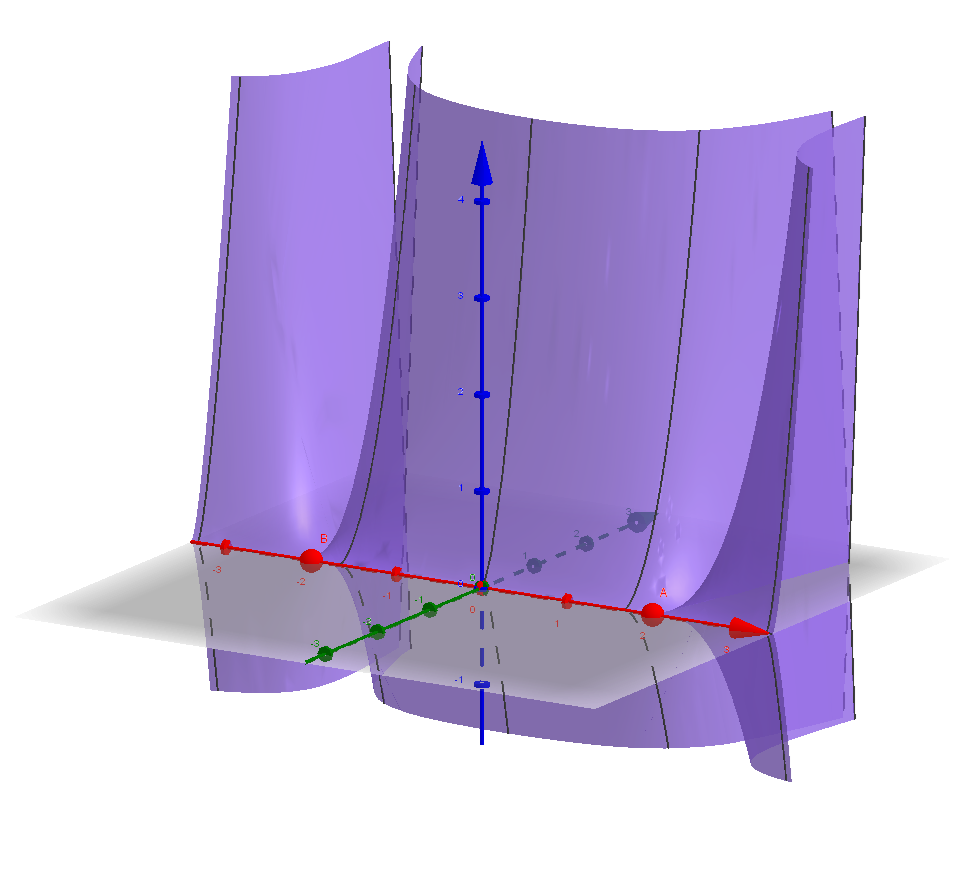}
        \caption{These figures show the cases $t=-1$, $t=0$, $t=1$, and $t=4$. The red points indicate cuspidal cross caps or cuspidal $S_1^-$ singularity.}
        \label{fig:cS1Par}
    \end{figure}

    \begin{eg}
        Consider the function germ $p(x,y^2)=x^2-y^2\in\mathfrak{m}^T_2$ and its deformation $p_t(x,y^2)=x^2-y^2-t$. The fold-type map germ associated with $p(x,y^2)$ has an $S_1^-$ singularity $(x,y^2,y(x^2-y^2))$, and its frontalisation has a $cS_1^-$ singularity $(x,y^2,y^3(x^2-y^2))$. The corresponding deformations are given by $(x,y^2,y(x^2-y^2-t))$ in Figure \ref{fig:S1Par} and $(x,y^2,y^3(x^2-y^2-t))$ in Figure \ref{fig:cS1Par}, respectively.
    \end{eg}

    \begin{dfn}
        A map germs $f:\R^2,0\to\R^3,0$ is said to be \textbf{$\mathcal{A}$-simple as frontal} if there is a finite number of frontal $\mathcal{A}$-equivalence classes such that for any smooth frontal deformation $F:\R^2\times\R^d,0\to\R^3,0$ of $f$ (i.e., $F(x,0)=f(x)$) and every $(x,t)\in\R^3\times\R^d$ in a sufficient small neighborhood of $0\in \R^3\times\R^d$, the germ of $f_t(x):=F(x,t)$ at $x\in\R^2$ lies in one of these frontal $\mathcal{A}$-equivalence classes.
    \end{dfn}
    
    \begin{cor}\label{cor:FrotanlSimple}
        A map germ $(x,y)\mapsto (x,y^2,y^3p(x,y^2))$ is simple as frontal if and only if $p(x,y^2)$ is $\mathcal{K}^T$-simple.
    \end{cor}
    \begin{proof}
        By Theorem \ref{thm:FrontalDeform}, any frontal deformation of $(x,y)\mapsto (x,y^2,y^3p(x,y^2))$ lies in the $\mathcal{A}$-orbit determined by $p(x,y^2)$.
    \end{proof}

\section{Application of criteria for tangent developable} \label{sec:application}
        A smooth surface in Euclidean three-space is called a developable surface if its Gaussian curvature vanishes everywhere. By Gauss's fundamental theorem, a developable surface is locally isometric to a planer domain. A developable surface is a well-known object. For instance, analytic developavle surface are locally classifed into four types: cones, cylinders, conical surfaces, and tangent developables (Theorem 1.5 in \cite{ITtext}).

    A \textbf{tangent developable} of a regular space curve $\gamma:\R\to\R^3$ is a surface ruled along the tangent direction of the space curve $\gamma$. Let $\qty{\bm{t},\bm{n},\bm{b}}$ be the Frenet-Serret frame of $\gamma$. Then, a tangent developable $F(u,v)$ of $\gamma$ is parameterised by 
        $$F(u,v) = \gamma(u)+v\bm{t}(u),$$
    where $u$ is arc-length parameter. For $\kappa(0)\not=0$, $\gamma$ is the singular locus of the tangent developable $F$ around the origin since 
        \begin{equation*}
            \begin{split}
                F_u(u,v)\times F_v(u,v) &= \qty{\gamma'(u)+v\bm{t}'(u)} \times \bm{t}(u) \\
                &= v\kappa(u)\bm{n}(u)\times\bm{b}(u) \ =\ v\kappa(u)\bm{t}(u)
            \end{split}
        \end{equation*}
    where  $'$ denotes the derivative with respect to the arc-length parameter $u$ of $\gamma$.
    \begin{figure}[h!]
        \centering
        \includegraphics[width=0.25\linewidth]{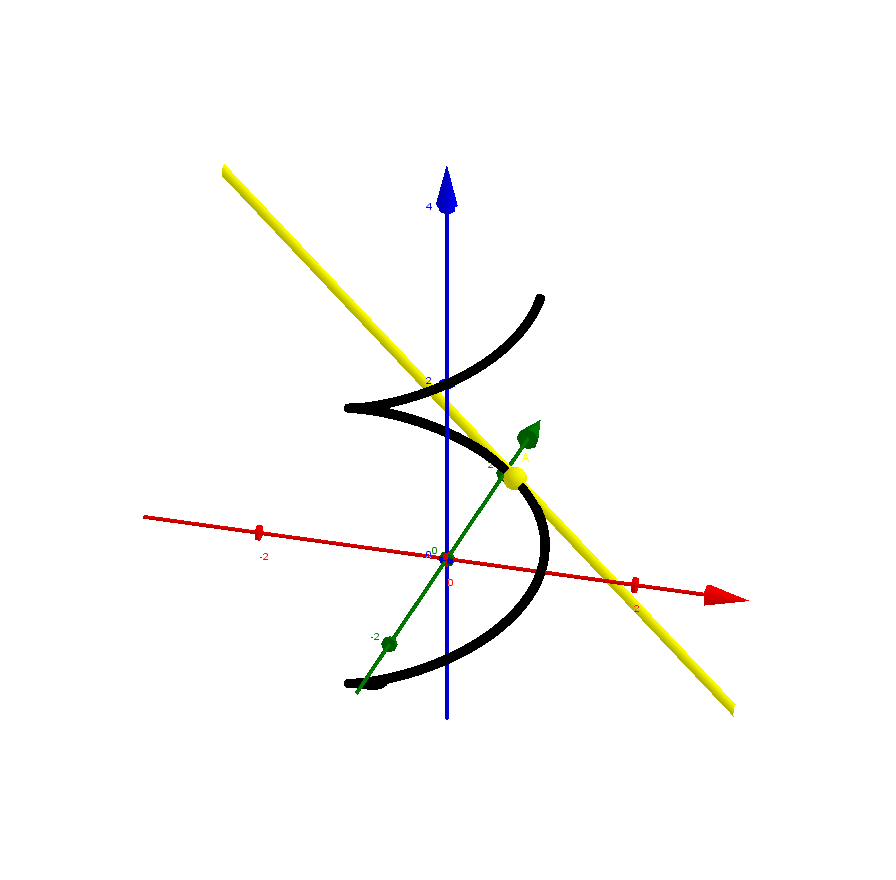}
        \includegraphics[width=0.25\linewidth]{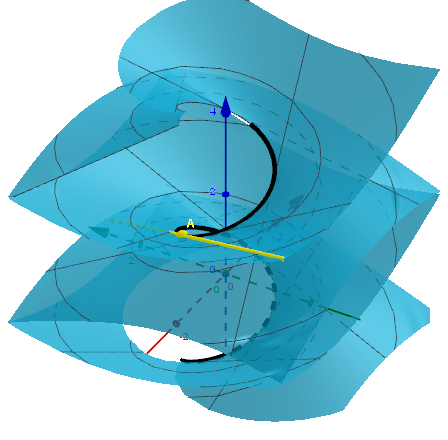}
        \includegraphics[width=0.25\linewidth]{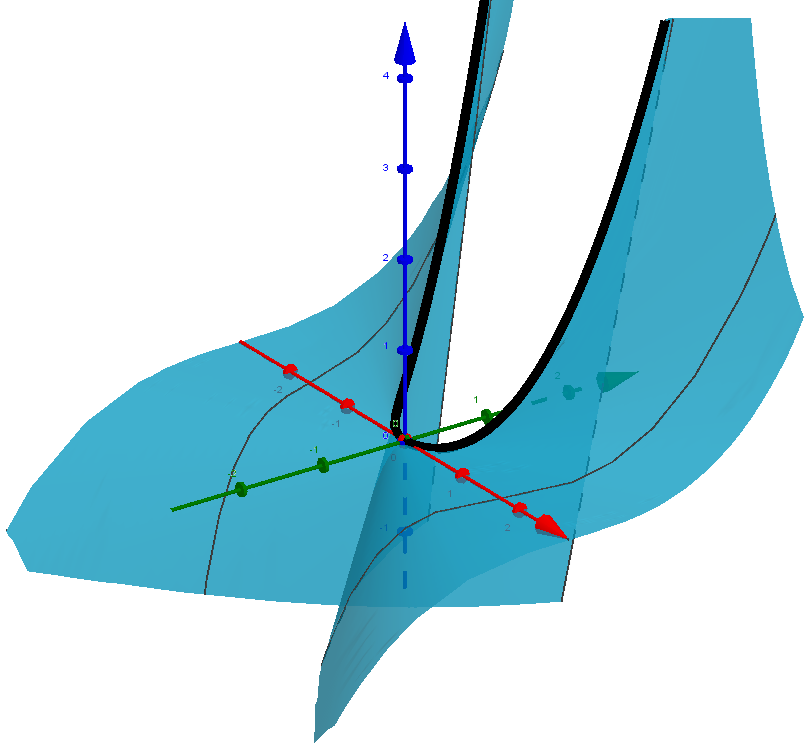}
        \caption{Examples of tangent developables. Left: the space curve $(\cos u,\sin u, u)$ with a tangent line. Center: its tangent developable. Right: the tangent developable of $(t,t^2,t^4)$, which has a cuspidal cross cap at the origin.}
        \label{fig:TanDev}
    \end{figure}

    Ishikawa \cite{IDev} gives a topologically classification of tangent developables according to the type of $\gamma$. Two map-germs $f,f':\R^2,0\to\R^3,0$ are called topologically (right-left) equivalent if there exist homeomorhism germs $\sigma:\R^2,0\to\R^2,0$ and $\tau:\R^3,0\to\R^3,0$ such that $\tau\circ f= f'\circ \sigma$. He state tangent developables have modality in tangent developables as topologically equivalence depending on a type of $\gamma$ (Theorem 7.1 in \cite{IDev}) whereas under $\mathcal{A}$-equivalent (which he calls differential topologically equivalence), they have modality (Theorem 5.1 in \cite{IDev}, this prove in \cite{IDetEnv} and \cite{IDevOsc}). 

    To work with the Fukui frame, we assume the curvature $\kappa$ of $\gamma$ is nonzero; in other words, the singular locus of $F(u,v)$ is a regular curve. Criteria of tangent developables can be obtained to change the coordinate of $F(u,v)$ to the Fukui frame.

    \begin{thm} \label{thm:TangentDevelopable}
        We assume that $\gamma$ is a regular curve, and curvature $\kappa$ is nonzero. Then, at $\bm{0}$, tangent developable has 
        \begin{itemize}
            \item a cuspidal edge if $\tau(0)\not=0$,
            \item a cuspidal cross cap ($cS_0$) if $\tau(0)=0$, $\tau'(0)\not=0$,
            \item a cuspidal $S_1^+$ if $\tau(0)=\tau'(0)=0$, $\tau''(0)\not=0$,
            \item a cuspidal $C_3^+$ if $\tau(0)=\tau'(0)=\tau''(0)=0$, $\tau'''(0)\not=0$, and
            \item a non $\mathcal{A}$-simple as frontal singularity if and only if 
                $$\tau(0)=\tau'(0)=\tau''(0)=\tau'''(0)=0.$$
        \end{itemize}
    \end{thm}
    \begin{rmk}
        The classification of the singularity types of a tangent developable up to a cuspidal edge, a cuspidal cross cap, a cuspidal $S_1^+$, and a cuspidal $C_3^+$ agrees with the results of Tanaka and Ohmoto \cite{TO}. Mond \cite{MondTD} also investigated the corresponding singularities in the case $\tau(0)=\cdots=\tau''''(0)=0$ from a different viewpoint, without using the present terminology. The new contribution of Theorem~\ref{thm:TangentDevelopable} is the characterization that $\tau(0)=\cdots=\tau''''(0)=0$ is equivalent to being non-simple within the class of frontal map-germs. In contrast, Ishikawa \cite{IDev} showed that under deformations restricted to the family of tangent developables, only a single $\mathcal{A}$-equivalence class appears within this class.
    
    \end{rmk}
    \begin{proof}
        Let $(s,t)$ be the coordinate by Fukui frame of the tangent developable $F(u,v)=\gamma(u)+v\bm{t}(u)$. By definition (i) and (ii) of Fukui frame in Section \ref{sec:Fukui}, $t=0$ is a singular locus $\gamma(u)=F(u,0)$. That is, $u(s,0)=s$ and $v(s,0)=0$. Thus, we set the asymptotic expansion of $(u,v)$ by $(s,t)$;
            $$\left\{\begin{array}{l}
                u(s,t) = s +U_1(s)t + U_2(s)t^2/2 + U_3(s)t^3/6 + \cdots \\
                v(s,t) = V_1(s)t + V_2(s)t^2/2 + V_3(s)t^3/6 + \cdots. \\
            \end{array}\right.$$
        If the coordinate change $\varphi:(s,t)\mapsto (u,v)$ is diffeomorphic,
            $$J_\varphi(0,0)=\left.\det\matrixDD{1+O^1(t)}{U_1(s)+O^1(t)}{O^1(t)}{V_1(s)+O^1(t)}\right|_{(s,t)=(0,0)} = V_1(0) \not= 0.$$
        By the Taylor expansion $g(x+h)=g(x)+g'(x)h+g''(x)h^2/2+\cdots$, we can expand $F\circ\varphi(s,t)$ as follows:
            \begin{equation*}
                \begin{split}
                    F\circ\varphi(s,t) &= \gamma(s) + \gamma'(s)\qty{U_1(s)t + U_2(s)t^2/2 + U_3(s)t^3/6 + \cdots}^1/1\\
                    &\hspace{3.33em} + \gamma''(s)\qty{U_1(s)t + U_2(s)t^2/2 + U_3(s)t^3/6 + \cdots}^2/2\\
                    &\hspace{3.33em} + \gamma'''(s)\qty{U_1(s)t + U_2(s)t^2/2 + U_3(s)t^3/6 + \cdots}^3/6 \ +\ \cdots\\
                    &\hspace{2.33em} + \qty{V_1(s)t + V_2(s)t^2/2 + V_3(s)t^3/6 + \cdots} \times \\
                    &\hspace{3.33em} + \big[ \bm{t}(s) + \bm{t}'(s)\qty{U_1(s)t + U_2(s)t^2/2 + U_3(s)t^3/6 + \cdots}^1/1 \\
                    & \hspace{6.6em} + \bm{t}''(s)\qty{U_1(s)t + U_2(s)t^2/2 + U_3(s)t^3/6 + \cdots}^2/2\\
                    & \hspace{6.6em} + \bm{t}'''(s)\qty{U_1(s)t + U_2(s)t^2/2 + U_3(s)t^3/6 + \cdots}^3/6 \ +\ \cdots \big] .
                \end{split}
            \end{equation*}
        We denote $F\circ \varphi(s,t)$ by $\gamma(s)+T_1(s)t^1/1+T_2(s)t^2/2+T_3(s)t^3/6+O^4(t)$, then
            $$\left\{\begin{array}{l}
                T_1(s) = \bm{t}(s)\qty{U_1 + V_1}\\
                T_2(s) = \bm{t}(s)\qty{U_2+V_2} + \bm{n}(s)\qty{\kappa U_1^2+2\kappa U_1V_1}\\
                T_3(s) = \bm{t}(s)\qty{*} + \bm{n}(s)\qty{*} +\bm{b}\qty{\langles{\gamma''',\bm{b}}U_1^3+3\langles{\bm{t}'',\bm{b}}U_1^2V_1}\\
            \end{array}\right.$$
        By definition (iii) of Fukui frame in Section \ref{sec:Fukui}, each $T_k$ is orthogonal to $\gamma'=\bm{t}$. Thus, $U_1+V_1=0$, $U_2+V_2=0$. By definition (iv) of Fukui frame in Section \ref{sec:Fukui}, $\langles{T_2,\bm{n}}^2=1$ since
            \begin{equation*}
                \begin{split}
                    t^2 &= \langles{T_1(s)+T_2(s)t+O^2(t),T_1(s)+T_2(s)t+O^2(t)} \\
                    &= \langles{T_2(s),T_2(s)} + O^3(t).
                \end{split}
            \end{equation*}
        Substituting $U_1+V_1=0$ to $\langles{T_2,\bm{n}}^2=1$, we obtain;
            $$1=\qty{\kappa U_1(U_1+2V_1)}^2 = \qty{-\kappa U_1^2}^2 \ \ \ \Leftrightarrow\ \ \ U_1(s)^2=\frac{1}{\kappa(s)}.$$
        Since we assumed that the curvature $\kappa$ of $\gamma$ does not vanish, then 
            $$0\not=\frac{1}{\kappa(s)} = U_1(s)^2=V_1(s)^2.$$
        This means that $\varphi:(s,t)\to(u,v)$ is diffeomorphism if and only if $\kappa(0)\not=0$.

        In conclusion, the Fukui frame of the tangent divelopable is given by the Frenet-Serret frame with the orientation of $\bm{n}$ undetermined, which We denote by $\qty{\bm{t},\pm\bm{n},\bm{b}}$. The coefficient $b_3(s)$ of tangent developable parameterized by Fukui frame is obtained as the inner product of $T_3(s)$ and $\bm{b}(s)$.
            \begin{equation*}
                \begin{split}
                    \langles{T_3(s),\bm{b}(s)} &= \langles{\gamma''',\bm{b}}U_1^3+3\langles{\bm{t}'',\bm{b}}U_1^2V_1 \\
                    &= \kappa\tau U_1^2(U_1 + 3V_1) \ =\ \tau(s)\times\qty{-2U_1(s)}
                \end{split}
            \end{equation*}
        The vinishing order of $b_3(s)=\langles{T_3(s),\bm{b}(s)}$ coincides with that of $\tau(s)$ since $U_1(0)$ is nonzero. Therefore, $\tau(0)\not=0$ if and only if the tangent developable has a cuspidal edge at the origin, and $\tau(0)=0$, and $\tau'(0)\not=0$ if and only if the tangent developable has a cuspidal cross cap at the origin.

        The remaining cases follow from the coeffcient $b_5(s)$ and $b_7(s)$ of the tangent developable parameterized by Fukui frame. Since the criteria for cuspidal Mond singularities only involve the component in binormal direction, computing in the same way yields
            \begin{equation*}
                \left\{\begin{split}
                    b_{05}\ &=\ \langles{T_5(s),\bm{b}(s)}|_{s=0} &=\ -\frac{\tau''(0)U_1(0)^3}{30} \\
                    b_{15}\ &=\ \langles{T_5(s),\bm{b}(s)}'|_{s=0} &=\ -\frac{\tau'''(0)U_1(0)^3}{30} \\
                    b_{25}\ &=\ \langles{T_5(s),\bm{b}(s)}''|_{s=0} &=\ -\frac{\tau''''(0)U_1(0)^3}{60} \\
                    b_{07}\ &=\ \langles{T_7(s),\bm{b}(s)}|_{s=0} &=\ -\frac{\tau''''(0)U_1(0)^5}{840} \\
                \end{split}\right.
            \end{equation*}
        Hance, this proves the theorem by Theorem \ref{thm:CriteriaCSk}, \ref{thm:CriteriaCBk}, \ref{thm:CriteriaCCk}, \label{thm:CriteriaCF4}, and Corollary \ref{cor:FrotanlSimple}. The open conditions of cuspidal $S_1$ and cuspidal $C_3$ are as follows:
            $$b_{23}b_{05}=-2\tau''(0)U_1\times\frac{-\tau''(0)U_1(0)^3}{30}>0, \ \ \ b_{33}b_{15}=-2\tau'''(0)U_1\times\frac{-\tau'''(0)U_1(0)^3}{30}>0$$
    \end{proof}

    \begin{eg}
        On the right of Figure \ref{fig:TanDev}, this tangent developable is generated by the curve $(t,t^2,t^4)$. The torsion of this curve is given by
            $$\frac{\det(\dot{\gamma},\ddot{\gamma},\dddot{\gamma})}{|\dot{\gamma}\times\ddot{\gamma}|^2} = \det \matrixTT{1}{2t}{4t^3}{0}{2}{12t^2}{0}{0}{24t}\frac{1}{196t^6+122t^4+4} = 12t+O^5(t).$$
    \end{eg}

\end{document}